\documentclass[11pt,a4paper,reqno]{amsart}
\usepackage[T1]{fontenc}
\usepackage{lmodern,amssymb,dsfont,microtype}
\usepackage[margin=28mm,top=24mm,bottom=25mm]{geometry}
\usepackage{xcolor}
\usepackage[numbers]{natbib}
\usepackage[hidelinks]{hyperref}
\providecommand{\doi}[1]{\href{https://doi.org/#1}{\nolinkurl{doi:#1}}}
\hypersetup{pdftitle={Optimal nonuniform Berry--Esseen bound with sharp weak dependence},
            pdfauthor={Moritz Jirak}}
\newtheorem{thm}{Theorem}[section]
\newtheorem{lem}[thm]{Lemma}
\newtheorem{prop}[thm]{Proposition}
\newtheorem{cor}[thm]{Corollary}
\theoremstyle{remark}
\newtheorem*{rem}{Remark}
\newcommand{\E}{\mathds E}
\renewcommand{\P}{\mathds P}
\newcommand{\R}{\mathds R}
\newcommand{\Z}{\mathds Z}
\newcommand{\N}{\mathds N}
\newcommand{\ad}{\mathfrak a}
\newcommand{\dd}{\mathrm d}
\newcommand{\ind}{\mathbf{1}}
\newcommand{\W}{\mathrm W}
\DeclareMathOperator{\Var}{Var}
\DeclareMathOperator{\Cov}{Cov}
\DeclareMathOperator{\Lip}{Lip}
\numberwithin{equation}{section}
\allowdisplaybreaks[1]
\title[Nonuniform Berry--Esseen bound with sharp weak dependence]
      {Optimal nonuniform Berry--Esseen bound with sharp weak dependence}
\author{Moritz Jirak}
\date{}

\begin{document}
\begin{abstract}
We establish a nonuniform Berry--Esseen bound for partial sums $S_n$ of
stationary sequences under a mild weak dependence condition. Let
$\theta_r$ measure, in $L^p$, the influence of the innovations at lag
$r$ on a single observation. If $p>2$ and
$\sum_{r\ge1}r^{1/2}\theta_r<\infty$, then the distribution function of
$S_n$, normalized by the limiting or the exact standard deviation,
differs from the standard normal one at the point $x$ by at most a
constant times $n^{1-(p\wedge3)/2}(1+|x|^p)^{-1}$. The weight is
optimal, and for $p\ge3$ the rate is $n^{-1/2}$. For $p\ge3$ we show by
lower bounds that the weight $r^{1/2}$ in the dependence condition
cannot be replaced by $r^{a}$ with $a<1/2$. In contrast to earlier
examples, this obstruction persists for every choice of the Gaussian
scale. The proof starts from a bound of order $n^{1/2-\min\{a,\,p/2-1\}}$
for the Wasserstein distance $\W_1$ under $\sum_{r\ge1}r^{a}\theta_r<\infty$
with $0<a\le1/2$, which is sharp in the dependence condition for every
$p>2$. It combines Stein's method with a dyadic decomposition over
lags. The Kolmogorov distance is then controlled by Mattner's
convolution inequality and a randomized concentration inequality in
the spirit of Chen and Shao, and the nonuniform bound by a method of
compositions that goes back to Bergstr\"om, Ul'yanov and Senatov.
\end{abstract}
\maketitle

\section{Introduction}

The Berry--Esseen theorem gives the rate of convergence in the central
limit theorem. For independent and identically distributed summands
with a finite third moment, the distribution function of the
normalized sum is within $O(n^{-1/2})$ of the normal one, uniformly on
the real line~\cite{berry,esseen_1942}. With only $p\in(2,3)$ moments
the rate is $n^{1-p/2}$; see Petrov~\cite[Ch.~V]{petrov_book_sums}.
Nagaev~\cite{nagaev:1965} showed that under a third moment the error
at the point $x$ is in fact $O(n^{-1/2}(1+|x|^3)^{-1})$.
Bikelis~\cite{bikelis_1966} extended this nonuniform bound to
independent summands with different laws and with moments of order
$p\in(2,3]$. The error at $x$ is then at most a constant depending only
on $p$ times the Lyapunov fraction of order $p$, divided by $1+|x|^p$.
For identically distributed summands this is of order
$n^{1-p/2}(1+|x|^p)^{-1}$. For accounts of these and of more general
results, see Petrov~\cite[p.~187]{petrov_1995} and
Shevtsova~\cite[Section~3.1.3]{shevtsova_2017}. Chen and
Shao~\cite{chen:shao:2001:nonuniform} later gave a proof by Stein's
method. Such nonuniform bounds retain the information about the tails
that the uniform bound discards, and the power of $|x|$ reflects the
number of finite moments.

This paper is concerned with dependent summands. Let
$S_n=X_1+\cdots+X_n$ be a sum of centered stationary random variables
with long-run variance $\sigma^2=\sum_{h\in\Z}\E X_0X_h>0$. We ask how
strongly the summands may depend on one another while the normal
approximation still satisfies
\begin{align}
 \sup_{x\in\R}(1+|x|^p)
 \big|\P(S_n\le \sigma\sqrt n\,x)-\Phi(x)\big|
 \lesssim n^{\,1-(p\wedge3)/2},\qquad p>2 ,
 \label{eq:intro-goal}
\end{align}
where $\Phi$ is the distribution function of a standard normal $Z$.
For independent and identically distributed summands and $2<p\le3$,
this is the inequality of Nagaev and Bikelis. Already in that case,
neither the power $p$ in the weight nor the rate can be improved in
general; see Section~\ref{sec:iid}.

We measure dependence as follows. Each $X_k$ is represented as a
function of a sequence of independent innovations, and $\theta_{r,p}$
denotes the largest change of $X_k$ in $L^p$, over $k$, when the two
innovations at distance $r$ from $k$ are replaced by independent
copies; see \eqref{eq:dependence}. These coefficients are a two-sided
version of Wu's replacement coefficients~\cite[Definition~1]{wu_2005}.
Our main result, Theorem~\ref{thm:nonuniform}, states that
\eqref{eq:intro-goal} holds whenever
\begin{align}
 \|X_0\|_p+\sum_{r\ge1}\sqrt r\,\theta_{r,p}<\infty .
 \label{eq:intro-condition}
\end{align}
The same estimate holds with $s_n=(\Var S_n)^{1/2}$ in place of
$\sigma\sqrt n$ for all sufficiently large $n$.
Section~\ref{sec:applications} verifies \eqref{eq:intro-condition} for
functionals of linear processes, augmented GARCH models of finite and
infinite order, iterated random functions and Volterra series.

\subsection*{Related work}
For dependent summands, Heinrich~\cite{heinrich_1990} studied nonuniform
bounds for random fields generated by independent inputs. Dedecker,
Merlev\`ede and Rio~\cite[Sections~2 and 3]{dedecker_minimal_distance_2009}
obtained rates in ideal and minimal distances from conditional estimates
on partial sums and their squares. For causal time series in the
present framework, we previously obtained a nonuniform bound for
$2<p\le3$ by finite-memory approximation~\cite[Theorem~2.1]{Jirak_2015_pol}.
For $p>3$, Theorem~2.4 of~\cite{jirak_be_aop_2016} gives the weight
$(1+|x|^p)^{-1}$ and the rate $n^{-1/2}(\log n)^{p/2}$ under
Assumption~2.1 there, with normalization by $s_n$.
In~\cite{jirak2022BJ:improve}, the sufficient dependence exponent
approaches $1/2$ as the moment order increases. Here the exponent
$1/2$ in \eqref{eq:intro-condition} is the same for every $p>2$, and
the rate carries no logarithmic factor.

\subsection*{Sharpness}
A Gaussian linear example in~\cite{jirak2022BJ:improve} shows why
exponents below $1/2$ can fail for normalization by $\sigma\sqrt n$.
In that example, however, $S_n/s_n$ is exactly standard normal, which
leaves open what can fail at the exact variance. The examples in
Section~\ref{sec:examples} answer this question at the $n^{-1/2}$ rate.
For any $0<b<1/2$, we construct a process with moments of all orders
and $\sum_{r\ge1}r^{\ad}\theta_{r,p}<\infty$ for every $\ad<b$ and
$p<\infty$, yet
\[
 \inf_{v>0}\,\sup_{x\in\R}\big|\P(S_n\le vx)-\Phi(x)\big|\asymp n^{-b}.
\]
Hence no choice of the Gaussian scale restores the rate $n^{-1/2}$
below the exponent $1/2$. The first construction gives an error at the
median, through a third cumulant of order $n^{-b}$. A symmetric
construction gives errors of opposite signs at two positive arguments,
through a fourth cumulant. A further example concerns the relative
error of Gaussian tail approximations. Even when
$\E\exp(\lambda X_0^2)<\infty$ for some $\lambda>0$, a relative error
of Cram\'er type on the range $0\le x\le c\sqrt{\log n}$ requires a
dependence exponent strictly larger than $1/2$.

\subsection*{The Wasserstein distance and fewer than three moments}
The first step of the proof is a bound for the Wasserstein distance
$\W_1$ that is of independent interest. Write $\Theta_{\ad,p}$ for the
left side of \eqref{eq:intro-condition} with $r^{\ad}$ in place of
$\sqrt r$. Theorem~\ref{thm:wasserstein} gives
\[
 \W_1(S_n,\sigma\sqrt n\,Z)\lesssim n^{1/2-\min\{\ad,\,p/2-1\}}
 \qquad\text{if }\Theta_{\ad,p}<\infty,\ p>2,\ 0<\ad\le1/2 .
\]
In particular, the distance is bounded under
\eqref{eq:intro-condition} with $p=3$. The exponent
$\min\{\ad,\,p/2-1\}$ is sharp in both parameters. For $2<p<3$, put
$\beta=p/2-1$. The examples above show that no decay exponent below
$\beta$ gives the rate $n^{-\beta}$ in the Kolmogorov distance, or the
corresponding rate $n^{1/2-\beta}$ in $\W_1$. For $\W_1$ this critical
decay is thus attained. For the Kolmogorov distance our argument uses
$\ad=1/2$, and the range $\beta\le\ad<1/2$ remains open.

\subsection*{Outline of the proof}
The Wasserstein estimate combines Stein's method with a decomposition
of each summand over dyadic intervals of lags, as in Liu, Xiao and
Wu~\cite{Wu_fuk_nagaev}. In Stein's equation, the dependence on a window
of innovations is removed by a conditional expectation, and a conditional
Cauchy--Schwarz inequality controls the resulting correction. This is
what permits the critical decay $\ad=p/2-1$ for $2<p<3$. To pass to
the Kolmogorov distance, we compare the dependent sum with a sum of
independent blocks. This requires a bound for the probability of an
interval whose width is the actual replacement error, for which we
adapt the randomized concentration inequality of Chen and
Shao~\cite[proof of Theorem~2.1, (5.1)--(5.3)]{chen:shao:2007:concentration}.
Mattner's convolution inequality~\cite{mattner:2024:convolution} then
turns the Wasserstein bound for the blocks into the uniform estimate.
For the factor $(1+|x|^p)^{-1}$, we replace one block at a time by a
Gaussian. A small shift in the remaining sum permits induction on the
block length, and a large shift is controlled by a Fuk--Nagaev
inequality. This is the method of compositions of
Bergstr\"om~\cite{bergstrom:1949:clt}, Ul'yanov~\cite{ulyanov:1977:nonuniform}
and Senatov~\cite[(6)--(9)]{senatov:1982:nonuniform}; see also
\cite[proof of Theorem~1]{senatov:1981:uniform} and
\cite[Ch.~4]{senatov_book_1998}.

\subsection*{Organization}
Section~\ref{sec:main-results} states the bounds.
Section~\ref{sec:examples} contains the lower bounds and
Section~\ref{sec:applications} the applications. The proofs occupy
Sections~\ref{sec:windows}--\ref{sec:proof-applications}.
Appendix~\ref{app:inequalities} records the Fuk--Nagaev and convolution
inequalities.

\section{Main results}\label{sec:main-results}

\subsection{Notation and setting}\label{sec:setting}

\textbf{Notation and conventions.} We assume throughout that the underlying probability spaces are rich enough. For a random variable $X$, we write $\E X$ for its expectation and, for $p>0$, set $\|X\|_p=\big(\E|X|^p\big)^{1/p}$.
For $p\geq1$, this is the usual $L^p$-norm. The symbols $\lesssim$ and $\gtrsim$ denote inequalities up to a multiplicative constant, and $\asymp$ means that both hold. For $a,b \in \R$, we put $a \vee b = \max\{a,b\}$, $a \wedge b = \min\{a,b\}$ and $(a)_+ = a \vee 0$. We set $\sum_{i = a}^b (\cdot) = 0$ if $a>b$. We separate distinct indices by commas. For two random variables $X,Y$, we write $X \stackrel{d}{=} Y$ for equality in distribution. For a set $\mathcal{I}$, we denote by $|\mathcal{I}|$ its cardinality.

Many ways to describe and quantify weak dependence have been proposed in the literature; see for instance \cite{bradley_book_vol1,doukhan_2007_book}. Our viewpoint is the following. Let $(\varepsilon_k)_{k \in \Z}$ be a sequence of independent and identically distributed random variables taking values in some measurable space. We consider a sequence of real-valued random variables $(X_k)_{k \in \Z}$, where we always assume that $X_k$ can be represented as
\begin{align}\label{eq_structure_condition}
X_k=g_k\big((\varepsilon_{k-j})_{j\in\Z}\big),\qquad k\in\Z,
\end{align}
where each $g_k$ is measurable for the product sigma-field. The key to this representation is how we measure dependence on the single coordinates $\varepsilon_{k+r}$, $\varepsilon_{k-r}$. To this end, let $(\varepsilon'_i)_{i\in\Z}$ be an independent copy of the innovations $(\varepsilon_k)_{k \in \Z}$. For $r\ge1$, denote by $X_k^{(r,')}$ the value of $g_k$ after replacing $\varepsilon_{k+r},\varepsilon_{k-r}$ simultaneously by $\varepsilon'_{k+r},\varepsilon'_{k-r}$ and keeping every other coordinate fixed, that is, we have
\begin{align*}
X_k^{(r,')} = g_k\big( \ldots, \varepsilon_{k+1+r}, \varepsilon_{k+r}', \varepsilon_{k+r-1}, \ldots,  \varepsilon_{k-r+1}, \varepsilon_{k-r}', \varepsilon_{k-r-1}, \ldots \big).
\end{align*}
For $p \geq 1$, $\ad \geq 0$, we then measure the dependence in terms of the coefficients
\begin{align}
\theta_{r,p}&=\sup_{k\in\Z}\big\|X_k- X_k^{(r,')} \big\|_p
       \quad(r\ge1),\qquad \theta_{0,p}=\|X_0\|_p,\nonumber\\
 \Theta_{\ad,p}  &=\theta_{0,p} +\sum_{r=1}^{\infty}r^\ad
                       \theta_{r,p}.
 \label{eq:dependence}
\end{align}
The coefficients $\theta_{r,p}$ need not be monotone in $r$.

\begin{rem}[Related dependence measures]
Near-epoch dependence measures the error in approximating $X_k$ by
its conditional expectation given a finite window of innovations
\cite[Definition~1]{jenish_prucha_2012_ned}. For $2\le p<\infty$,
\eqref{eq:point} bounds this error, uniformly in $k$, by
$\sqrt{p-1}\,(\sum_{r\ge m}\theta_{r,p}^2)^{1/2}$ when $m$ is the
first omitted lag. For a causal Bernoulli shift, only $\varepsilon_{k-r}$
of the two resampled innovations enters $X_k$. Then \eqref{eq:dependence} gives
Wu's physical (or functional) dependence measure, with the supremum
over $k$ allowing for time-inhomogeneous filters
\cite{wu_2005,wu_2011_asymptotic_theory}.
\end{rem}

\begin{rem}[On the representation]
On $\N$, successive conditional quantiles give any real-valued process
a representation in law of the form $X_k=g_k(U_1,\ldots,U_k)$ with
independent uniform innovations. See Rosenblatt~\cite{rosenblatt:book}
and R\"uschendorf and de Valk~\cite[Theorem~3]{rueschendorf_valk_1993}. For a stationary process
on $\Z$ we assume \eqref{eq_structure_condition}. The condition
$\Theta_{\ad,p}<\infty$ must be verified for the chosen innovations and
filters. For dynamical systems, Cuny, Dedecker, Korepanov and
Merlev\`ede use Markov-chain representations for slowly and quickly
mixing maps \cite{cuny_dedecker_korepanov_merlevede_2019,cuny_quickly_2020}.
Their construction for nonuniformly hyperbolic maps uses observables of
both the past and the future of a renewal chain \cite{cuny:comm:math:phy:2024}.
\end{rem}

For a finite interval $I$ of integers, write
\[
 S_I=\sum_{k\in I}X_k,\qquad S_n=\sum_{k=1}^nX_k,\qquad s_n^2=\Var S_n .
\]
Let $Z$ be standard normal with distribution function $\Phi$ and density
$\phi$. Write $\sigma^2$ for the sum of the covariance series whenever it converges
absolutely, and define $F_n$ when $\sigma^2>0$. Thus
\[
 \sigma^2=\sum_{h\in\Z}\Cov(X_0,X_h),\qquad
 F_n(x)=\P(S_n\le \sigma\sqrt n\,x).
\]
For $V,W$ with distribution functions $F_V,F_W$, write
\[
 d_{\mathrm K}(V,W)=\sup_{x\in\R}|F_V(x)-F_W(x)|,\qquad
 \W_1(V,W)=\inf_{(V',W')}\E|V'-W'|.
\]
In the second formula $V,W$ are integrable and the infimum runs over
all couplings of their laws. We use the equivalent formulas in
\eqref{eq:wasserstein-duality}. For centered $V$, the third and fourth
cumulants, when finite, are
\[
 \kappa_3(V)=\E V^3,\qquad
 \kappa_4(V)=\E V^4-3(\E V^2)^2 .
\]

\subsection{Upper bounds}\label{sec:upper}

Throughout this subsection, $(X_k)_{k\in\Z}$ is a centered stationary
sequence with representation \eqref{eq_structure_condition}, and
$S_n=\sum_{k=1}^nX_k$. The constants in the upper bounds may depend on
$p$, $\ad$, the dependence sum $\Theta_{\ad,p}$ in
\eqref{eq:dependence}, and $\sigma$. They are uniform in $n$ and $x$.

\begin{thm}[Wasserstein bound]\label{thm:wasserstein}
Suppose that $\Theta_{\ad,p}<\infty$
for some $p>2$ and $0<\ad\le1/2$, and put
\begin{align}
 \zeta=\min\{\ad,\,p/2-1\}. \label{eq:zeta}
\end{align}
Then the covariance series $\sigma^2=\sum_{h\in\Z}\E X_0X_h$ converges
absolutely. If $\sigma^2>0$ and $Z$ is standard normal, there is a
constant $C$ such that, for every $n\ge1$,
\begin{align}
 \W_1(S_n,\sigma\sqrt n\,Z)\le C n^{1/2-\zeta}. \label{eq:main-w}
\end{align}
The same bound holds with $s_n=(\Var S_n)^{1/2}$ in place of
$\sigma\sqrt n$. In particular, both distances are bounded in $n$ if
$\Theta_{1/2,3}<\infty$.
\end{thm}

\begin{thm}[Uniform Berry--Esseen bound]\label{thm:uniform}
Suppose that $\Theta_{1/2,p}<\infty$
for some $p>2$ and that $\sigma^2=\sum_{h\in\Z}\E X_0X_h>0$. There is
a constant $C$ such that, for every $n\ge1$,
\begin{align}
 \sup_{x\in\R}\big|\P(S_n\le\sigma\sqrt n\,x)-\Phi(x)\big|
 \le C n^{1-(p\wedge3)/2}, \label{eq:main-k}
\end{align}
where $\Phi$ is the standard normal distribution function. For all
sufficiently large $n$, the same bound holds with $s_n=(\Var S_n)^{1/2}$
in place of $\sigma\sqrt n$.
\end{thm}

\begin{thm}[Nonuniform Berry--Esseen bound]\label{thm:nonuniform}
Suppose that $\Theta_{1/2,p}<\infty$
for some $p>2$ and that $\sigma^2=\sum_{h\in\Z}\E X_0X_h>0$.
There is a constant $C_p$ such that, for every $n\ge1$ and $x\in\R$,
\begin{align}
 \big|\P(S_n\le\sigma\sqrt n\,x)-\Phi(x)\big|
 \le \frac{C_p\,n^{1-(p\wedge3)/2}}{1+|x|^p}, \label{eq:main-nonuniform}
\end{align}
where $\Phi$ is the standard normal distribution function. Thus the
rate is $n^{1-p/2}$ for $2<p<3$ and $n^{-1/2}$ for $p\ge3$. For all
sufficiently large $n$, the same bound holds with $s_n=(\Var S_n)^{1/2}$
in place of $\sigma\sqrt n$.
\end{thm}

Theorem~\ref{thm:uniform} is contained in Theorem~\ref{thm:nonuniform}.
We state it separately since it is the first step in the proof of the
latter.

\subsection{Sharpness}\label{sec:sharpness}

\noindent\textit{The moment condition.}
For $2<p<3$ and $\ad=1/2$, the
rates in all three theorems are those of independent summands with $p$
moments. By the example in Section~\ref{sec:iid}, they cannot be
improved in general, up to logarithmic factors, and neither can the
power $p$ in the weight of \eqref{eq:main-nonuniform}.

\smallskip
\noindent\textit{The dependence condition for $p\ge3$.}
The exponent $\ad=1/2$ in the condition
$\Theta_{1/2,p}<\infty$ is sharp even
if the Gaussian scale may depend on $n$. In the linear example of
Proposition~\ref{prop:linear} all the error comes from $s_n-\sigma\sqrt n$.
In Proposition~\ref{prop:third-cumulant} the error at zero alone gives
a lower bound for every scale. Proposition~\ref{prop:all-scales} gives
the same orders under symmetry, and Corollary~\ref{cor:all-exponents}
uses one symmetric process for every $\ad<1/2$.
Proposition~\ref{prop:coboundary} concerns a different question, the
relative error of a Gaussian tail approximation.

\smallskip
\noindent\textit{The Wasserstein bound.}
In Theorem~\ref{thm:wasserstein} the exponent $\zeta$ in
\eqref{eq:zeta} is sharp for every $p>2$. If $\zeta=\ad<1/2$ and
$\epsilon>0$, choose $\ad<b<\min\{\ad+\epsilon,1/2\}$. The process in
Proposition~\ref{prop:third-cumulant} has moments of all orders and
$\Theta_{\ad,p}<\infty$, yet $\inf_{v>0}\W_1(S_n,vZ)\asymp n^{1/2-b}$.
Hence $n^{1/2-\zeta}$ cannot be replaced by $n^{1/2-\zeta-\epsilon}$.
If $\zeta=p/2-1<1/2$, the same conclusion holds for independent
summands by \eqref{eq:iid-w-lower}. For $\zeta=1/2$ the bound is of
order one, as for independent summands.

\smallskip
\noindent\textit{The Kolmogorov distance for $2<p<3$.}
Put $\beta=p/2-1$. Given
$0\le\ad<\beta$, choose $\ad<b<\beta$.
Proposition~\ref{prop:third-cumulant} then gives
$\Theta_{\ad,p}<\infty$ and a Kolmogorov error of order $n^{-b}$
even after optimizing the Gaussian scale. Thus $\ad<\beta$ cannot
suffice for the rate $n^{-\beta}$ in Theorems~\ref{thm:uniform}
and~\ref{thm:nonuniform}. Whether an exponent $\beta\le\ad<1/2$
suffices at this rate remains open. The Wasserstein bound and the
Gaussian comparison \eqref{eq:uniform-gaussian-blocks} hold at
$\ad=\beta$. The restriction to $\ad=1/2$ comes from the concentration
inequality of Lemma~\ref{lem:concentration}, where the mixed second
differences are controlled through \eqref{eq:squared-tails}.

\section{Lower bounds and counterexamples}\label{sec:examples}

Section~\ref{sec:iid} shows that the moment condition, the weight and
the rates for $2<p<3$ are sharp already for independent summands. The
remaining subsections concern the dependence condition. They treat, in
turn, the limiting variance, a freely chosen Gaussian scale, and the
relative error in a Gaussian tail. Proofs are in
Section~\ref{sec:proof-counterexamples}.

\subsection{Independent summands}\label{sec:iid}

Fix $p>2$. The power $p$ in the weight of \eqref{eq:main-nonuniform}
is already sharp for independent summands. Let $Y_1,Y_2,\ldots$ be independent
copies of a symmetric random variable with
$\P(Y_1>u)\asymp u^{-p}(\log u)^{-2}$ for $u\ge e$. Then
$\E|Y_1|^p<\infty$. Write $\sigma^2=\Var Y_1$ and $S_n=\sum_{i=1}^nY_i$.
At $n=1$, for every $\epsilon>0$,
\[
 \lim_{x\to\infty}x^{p+\epsilon}
 \big|\P(Y_1>\sigma x)-(1-\Phi(x))\big|=\infty .
\]
For $2<p<3$ the same law shows that the power of $n$ is sharp. Set
$\beta=p/2-1$, $x_n=L\sqrt{\log n}$ with $L>\sqrt{2\beta}$, and
$y_n=\sigma\sqrt n\,x_n$. Write $\pi_n=\P(Y_1>2y_n)$.
By symmetry and independence, each event
$\{Y_i>2y_n,\ S_n-Y_i\ge-y_n\}$ has probability at least $\pi_n/2$.
Two such events intersect with probability at most $\pi_n^2$.
Since $n\pi_n\to0$, inclusion--exclusion gives
\[
 \P(S_n>y_n)\ge \tfrac12 n\pi_n-\tbinom n2\pi_n^2
 \gtrsim n^{-\beta}(\log n)^{-p/2-2}.
\]
The Gaussian tail at $x_n$ is at most $n^{-L^2/2}$. Hence
$x_n^p|F_n(x_n)-\Phi(x_n)|\gtrsim n^{-\beta}(\log n)^{-2}$,
which rules out a bound of order $n^{-\beta-\epsilon}$ for any $\epsilon>0$.
The same lower bound holds at every level $y\in[y_n,2y_n]$, since
$\P(Y_1>2y)\ge\P(Y_1>4y_n)\asymp\pi_n$ there. Integrating over this
interval in \eqref{eq:wasserstein-duality} gives
\begin{align}
 \W_1(S_n,\sigma\sqrt n\,Z)
 \ge\int_{y_n}^{2y_n}\big(\P(S_n>y)-\P(\sigma\sqrt n\,Z>y)\big)\,\dd y
 \gtrsim n^{(3-p)/2}(\log n)^{-(p+3)/2}. \label{eq:iid-w-lower}
\end{align}
Thus the rate $n^{1-p/2}$ in Theorems~\ref{thm:uniform}
and~\ref{thm:nonuniform} and the rate $n^{(3-p)/2}$ in
Theorem~\ref{thm:wasserstein} are sharp up to logarithmic factors.

\subsection{The limiting variance below the critical exponent}

The Gaussian linear example in~\cite{jirak2022BJ:improve} isolates the
effect of using the limiting variance. Its partial sums are Gaussian,
so $d_{\mathrm K}(S_n,\sigma\sqrt n\,Z)$ and
$\W_1(S_n,\sigma\sqrt n\,Z)$ can be computed from $s_n$ and $\sigma\sqrt n$.
The variance calculation in Section~\ref{sec:proof-lower-linear},
\eqref{eq:linear-variance-gap}, gives
\begin{align*}
 \sigma^2-s_n^2/n\asymp n^{-b},\qquad
 \sigma\sqrt n-s_n\asymp n^{1/2-b}.
\end{align*}
The first discrepancy determines the Kolmogorov error and the second
the Wasserstein error. Both distances are zero at the exact standard
deviation.

\begin{prop}\label{prop:linear}
For every $0\le\ad<b<1/2$, there is a centered stationary causal
process with $\Theta_{\ad,p}<\infty$ for every finite $p\ge1$ and
$\sigma^2>0$, for which
\begin{align}
 d_{\mathrm K}(S_n,\sigma\sqrt n\,Z)\asymp n^{-b},\qquad
 \W_1(S_n,\sigma\sqrt n\,Z)\asymp n^{1/2-b}. \label{eq:linear-distances}
\end{align}
With $s_n^2=\Var S_n$, one has $S_n\sim\mathcal N(0,s_n^2)$ exactly.
\end{prop}

Theorem~\ref{thm:wasserstein} gives the complementary upper bound
$\W_1(S_n,\sigma\sqrt n\,Z)\lesssim n^{1/2-\ad}$ for every $\ad<b$,
here and in the nonlinear examples below.

\subsection{Two Gaussian walks and a nonlinear perturbation}
\label{sec:counter-construction}

Take two independent sequences $(\xi_k)$ and $(\varepsilon_k)$ of
i.i.d.\ standard normals. Use $(\varepsilon_k,\xi_k)$ as the innovation
at time $k$, and put
\begin{align}
 B_n=\frac1{\sqrt{2n}}\sum_{k=1}^n\xi_k,\qquad
 T_n=\frac1{\sqrt{2n}}\sum_{k=1}^n\varepsilon_k,\qquad
 G_n=B_n+T_n.
 \label{eq:two-walks}
\end{align}
The two walks are independent and each has variance $1/2$.
We construct the perturbation from $(\varepsilon_k)$ alone. Conditional
on that sequence the remaining term $B_n$ has law $\mathcal N(0,1/2)$.

Choose a nonnegative Lipschitz function $w$ on $[0,1]$, zero at both
ends, with $\int_0^1w(u)^2\,\dd u=1$. For every sufficiently large
dyadic $L$, put
\begin{align}
 a_{r,L}=\frac{w(r/L)}{\big(\sum_{j=0}^{L-1}w(j/L)^2\big)^{1/2}}
 \quad(0\le r<L),\qquad
 Z_{k,L}=\sum_{r=0}^{L-1}a_{r,L}\varepsilon_{k-r},
 \label{eq:moving-average}
\end{align}
and set $a_{r,L}=0$ otherwise. Each $Z_{k,L}$ is standard normal.
For the cumulant examples one may take $w(u)=\sqrt2\sin(\pi u)$.
The freedom to choose $w$ will be useful for the tail obstruction.

Fix $0<b<1/2$ and take $c_L=L^{1/2-b}$. For a twice continuously
differentiable $g$ whose first two derivatives grow at most
polynomially, define
\begin{align}
 X_k=\frac{\varepsilon_k+\xi_k}{\sqrt2}
       +\sum_L c_L\big(g(Z_{k,L})-g(Z_{k-1,L})\big).
 \label{eq:hermite-process}
\end{align}
All sums over $L$ are dyadic. The differences are taken before summing
over $L$; the separate series of endpoint values need not converge.
Summing over $k$ gives
\begin{align}
 S_n/\sqrt n=G_n+R_n,\qquad
 R_n=\frac1{\sqrt n}\sum_L c_L\big(g(Z_{n,L})-g(Z_{0,L})\big).
 \label{eq:perturbed-walk}
\end{align}
Section~\ref{sec:proof-lower-scales} proves convergence of these series,
the dependence estimates and $\sigma^2=1$.

The initial window is independent of $G_n$. For the dyadic length
$L_n\in(n/2,n]$, \eqref{eq:window-correlation} gives
\[
 \Cov(Z_{0,L_n},G_n)=0,\qquad
 \Cov(Z_{n,L_n},G_n)\asymp1,\qquad c_{L_n}/\sqrt n\asymp n^{-b}.
\]
Yet shifting this window by one observation changes each weight by
only $O(L_n^{-3/2})$. The conditional expansion \eqref{eq:conditional-cdf}
has first-order term
$-\phi(x)\E[R_n\mid G_n=x]$, and its remainder is $O(\E R_n^2)$
uniformly in $x$.

\subsection{A third-cumulant obstruction at the median}

Put $H_2(u)=u^2-1$ and take $g=H_2$. For independent standard
normals $Z,Z'$ and real $t$,
\begin{align*}
 \kappa_3\big(Z+tH_2(Z)\big)=6t+8t^3,\qquad
 \kappa_3\big(Z+tH_2(Z')\big)=8t^3.
\end{align*}
Both variables have variance $1+2t^2$. The linear term is
$3t\E[Z^2H_2(Z)]=6t$. In \eqref{eq:hermite-process} the analogous
mixed moment is determined by Gaussian regression. For jointly standard
normal $Y,G$ with correlation $\rho$,
\[
 \E[H_2(Y)\mid G=x]=\rho^2(x^2-1).
\]
At $x=0$ the two windows thus give a positive error in
\eqref{eq:conditional-cdf}, while $\P(vZ\le0)=1/2$ for every $v>0$.

\begin{prop}\label{prop:third-cumulant}
For every $0<b<1/2$ there is a centered stationary causal process
with $\sigma^2=1$ and $\Theta_{\ad,p}<\infty$ for every
$0\le\ad<b$ and $1\le p<\infty$, such that
\begin{align}
 \inf_{v>0}d_{\mathrm K}(S_n,vZ)\asymp n^{-b},\qquad
 \inf_{v>0}\W_1(S_n,vZ)\asymp n^{1/2-b}.
 \label{eq:third-gaussian}
\end{align}
The same orders hold at $v=\sqrt n$ and $v=s_n$. Moreover,
$s_n^2/n=1+O(n^{-2b})$ and $\kappa_3(S_n/s_n)\asymp n^{-b}$.
The lower bounds also hold for a process driven by scalar Gaussian innovations.
\end{prop}

For i.i.d.\ centered $Y_k$ with variance one and a finite third
absolute moment, additivity of cumulants gives
\[
 \kappa_3\Big(n^{-1/2}\sum_{k=1}^nY_k\Big)=n^{-1/2}\kappa_3(Y_1).
\]
In Proposition~\ref{prop:third-cumulant} the mixed moment with the
walk has order $n^{-b}$. Its contribution at the median appears in
\eqref{eq:third-cdf}.

\subsection{A bounded nonlinear perturbation}
\label{sec:counter-cutoff}

In \eqref{eq:hermite-process} take $g$ smooth and nondecreasing, zero
on $(-\infty,1]$ and one on $[2,\infty)$. Write
$\rho_{n,L}=\Cov(Z_{n,L},G_n)$. Gaussian regression at $G_n=0$ gives
\[
 \Var(Z_{0,L}\mid G_n=0)=1,\qquad
 \Var(Z_{n,L}\mid G_n=0)=1-\rho_{n,L}^2 .
\]
This decreases the mean of the cutoff at the final endpoint. For
$L\in(n/2,n]$ the decrease is bounded below by a positive constant.
Thus the conditional mean of $R_n$ is negative near zero, and
\eqref{eq:conditional-cdf} gives a positive error there.
Section~\ref{sec:proof-cutoff} derives both bounds in
\eqref{eq:third-gaussian} from this estimate.

\subsection{A fourth-cumulant obstruction under symmetry}

Now take $g=H_3$, where $H_3(u)=u^3-3u$. Changing the signs of all
innovations changes the sign of every $X_k$. The process is therefore
symmetric, and its third cumulants vanish. The independent Gaussian
summand makes the distribution continuous, so there is no error at
zero. Instead, $\E[H_3(Y)\mid G=x]=\rho^3H_3(x)$ gives a
fourth-cumulant term in the expansion. Since $H_3(1)<0<H_3(2)$,
the errors at these two positive levels have opposite signs. Changing
the Gaussian scale moves its distribution function in the same
direction at both levels and cannot remove both errors.

\begin{prop}\label{prop:all-scales}
For every $0<b<1/2$ there is a centered stationary causal process
with $\sigma^2=1$ and $\Theta_{\ad,p}<\infty$ for all $0\le\ad<b$
and $1\le p<\infty$, such that
\begin{align}
 \inf_{v>0}d_{\mathrm K}(S_n,vZ)\asymp n^{-b},\qquad
 \inf_{v>0}\W_1(S_n,vZ)\asymp n^{1/2-b}. \label{eq:best-gaussian}
\end{align}
The finite-dimensional laws of the process are invariant under
simultaneous change of sign. In particular, $\kappa_3(S_n)=0$ for
every $n$. Moreover, $s_n^2/n=1+O(n^{-2b})$ and
$\kappa_4(S_n/s_n)\asymp n^{-b}$. The same orders in
\eqref{eq:best-gaussian} hold at $v=\sqrt n$ and $v=s_n$.
The lower bounds also hold for a process driven by scalar Gaussian innovations.
\end{prop}

At the exact standard deviation, the leading term in
\eqref{eq:hermite-exact-cdf} is the fourth-cumulant term of an
Edgeworth expansion. Section~\ref{sec:proof-symmetric} obtains it
directly by conditioning and Taylor's formula.

\subsection{One process for all exponents below one half}

The power weights above depend on $b$. Keeping $g=H_3$ and replacing
them by $c_L=\log L$ gives a single symmetric process for every
exponent below $1/2$.

\begin{cor}\label{cor:all-exponents}
There is a centered symmetric stationary causal process with $\sigma^2=1$
and $\Theta_{\ad,p}<\infty$ for every $0\le\ad<1/2$ and
$1\le p<\infty$, for which
\begin{align}
 \inf_{v>0}d_{\mathrm K}(S_n,vZ)\asymp\frac{\log n}{\sqrt n},\qquad
 \inf_{v>0}\W_1(S_n,vZ)\asymp\log n. \label{eq:best-gaussian-log}
\end{align}
The same orders hold at $v=\sqrt n$ and $v=s_n$. The lower bounds
also hold for a process driven by scalar Gaussian innovations.
\end{cor}

Since the weight in \eqref{eq:main-nonuniform} is at least one,
\eqref{eq:best-gaussian-log} also rules out the $n^{-1/2}$ rate for $p\ge3$ below
the exponent $1/2$, even after optimizing the Gaussian scale.

\subsection{A relative-tail obstruction with the exact variance}

For $p\ge3$, Theorem~\ref{thm:nonuniform} bounds the absolute error in an upper tail by $C n^{-1/2}(1+x^p)^{-1}$,
for either $v_n=\sigma\sqrt n$ or $v_n=s_n$ and all large $n$.
Dividing by $1-\Phi(x)$ and using Mills' inequality gives, for $x\ge0$,
\begin{align}
 \bigg|\frac{\P(S_n>v_n x)}{1-\Phi(x)}-1\bigg|
 \lesssim \frac{(1+x)e^{x^2/2}}{\sqrt n\,(1+x^p)} .
 \label{eq:relative-from-nonuniform}
\end{align}
The tail ratio thus tends to one uniformly up to $\sqrt{\log n}$.
A Cram\'er relative error of order $(1+x^3)/\sqrt n$ on a prescribed
window asks for the stronger absolute bound
\begin{align}
 \big|\P(S_n>v_nx)-(1-\Phi(x))\big|
 \lesssim\frac{(1+x^3)(1-\Phi(x))}{\sqrt n},
 \qquad 0\le x\le c\sqrt{\log n}. \label{eq:cramer-tail-weight}
\end{align}
For i.i.d.\ centered variables with positive variance and a moment
generating function finite near zero, the classical Cram\'er estimate
gives this rate on the stated logarithmic window
(Petrov~\cite[Ch.~VIII]{petrov_book_sums}).
To compare the two weights at the same $x$, we add the coboundary
$U_k-U_{k-1}$ in \eqref{eq:construction} to the increments of a
Gaussian walk. A nearly flat moving average
detects paths on which the walk ends just below the prescribed level.
On those paths the coboundary can push the sum across it.

\begin{prop}\label{prop:coboundary}
Fix $1\le p<\infty$, $c>0$ and
\begin{align*}
 \tfrac12\le\ad<\tfrac12+\frac{c^2}{2p}.
\end{align*}
There is a centered stationary causal process with Gaussian innovations,
$\E\exp(\lambda X_0^2)<\infty$ for some $\lambda>0$,
$\Theta_{\ad,p}<\infty$, $\sigma^2=1$,
$\Var S_n=n+O(\sqrt n)$ and $|\E S_n^3|=O(n)$.
For both $v_n=\sqrt n$ and $v_n=s_n$, the absolute error is
$O(n^{-1/2}(1+|x|^p)^{-1})$ uniformly in $x$ for the prescribed $p$, and, with
$x_n=c\sqrt{\log n}$,
\begin{align}
 \sup_{0\le x\le x_n}
 \bigg|\frac{\P(S_n>v_nx)}{1-\Phi(x)}-1\bigg|\longrightarrow0.
 \label{eq:coboundary-tail-ratio}
\end{align}
There are constants $C>0$ and $0<\eta<\min(1/2,c^2/2)$ such that, for all
sufficiently large dyadic $n$,
\begin{align}
 \P(S_n>v_n x)-(1-\Phi(x))
 \ge C n^{\eta-1/2}\phi(x),
 \qquad x_n-x_n^{-1}\le x\le x_n ,
 \label{eq:excess}
\end{align}
both for $v_n=\sqrt n$ and for $v_n=s_n$. In particular, throughout
the same interval,
\begin{align}
 \frac{\P(S_n>v_n x)}{1-\Phi(x)}-1\ge C n^{\eta-1/2}x .
 \label{eq:excess-relative}
\end{align}
\end{prop}

Thus light marginal tails and convergence of the tail ratio do not
give the Cram\'er rate. The excess mass in \eqref{eq:excess} still
vanishes relative to the Gaussian tail, but more slowly than that rate.
The lower bound \eqref{eq:excess} shows that
\eqref{eq:cramer-tail-weight} for the whole class requires
$\ad\ge1/2+c_p$, where $c_p=c^2/(2p)\asymp p^{-1}$ for fixed $c>0$.
The construction leaves equality at $1/2+c_p$ undecided. The same
necessary condition holds with any fixed polynomial positive on the
window in place of $1+x^3$. The comparison with the polynomial weight
is given in Section~\ref{sec:proof-lower-tail}, \eqref{eq:weight-comparison}.

\section{Applications}\label{sec:applications}

We apply the bounds to functions of finitely many consecutive observations.
For a single observation we use the H\"older argument from
joint work with K\"ostenberger~\cite[Proposition~1, (26)--(27)]{jirak:koestenberger:2024:arxiv}.
For $d$ successive observations, \eqref{eq:examples-transfer} sums the
changes at all $d$ lags. Section~\ref{sec:proof-applications} gives the details.

Let $(Y_k)_{k\in\Z}$ be a stationary causal process, with $Y_k$ given
by the same function of $(\varepsilon_k,\varepsilon_{k-1},\ldots)$ at each time. It may take values in
a separable Banach space. For a fixed $d\ge1$ put
$V_k=(Y_k,\ldots,Y_{k-d+1})$, and give the product space the sum of
the coordinate norms. Consider
\begin{align}
 X_k=f(V_k)-\E f(V_k),\qquad
 |f(v)-f(w)|\le L\|v-w\|^\eta
               \big(1+\|v\|+\|w\|\big)^\kappa ,
 \label{eq:examples-functional}
\end{align}
where $0<\eta\le1$ and $\kappa\ge0$. Fix $p>2$ and suppose
$\|Y_0\|_q<\infty$ for $q\ge\max\{1,p(\eta+\kappa)\}$. Here
$\|Y_0\|_q=(\E\|Y_0\|^q)^{1/q}$. Then $X_0\in L^p$.

In the examples below we assume $\sigma^2=\sum_h\E X_0X_h>0$.
Once $\Theta_{1/2,p}<\infty$ is verified,
Theorems~\ref{thm:wasserstein}--\ref{thm:nonuniform} give all three
bounds, with the rate $n^{1-(p\wedge3)/2}$ in \eqref{eq:main-k} and
\eqref{eq:main-nonuniform} and with $\zeta=(p\wedge3)/2-1$ in
\eqref{eq:main-w}. For the Wasserstein bound alone it suffices that
$\Theta_{\ad,p}<\infty$ with $\ad=(p\wedge3)/2-1$. In the criteria
below this replaces the weight $\sqrt r$ by $r^{\ad}$, and a decay
exponent larger than $3/2$ by one larger than $1+\ad$.

\subsection{Functionals of linear processes}

Let the innovations take values in a separable Banach space and let
$A_j$, $j\ge0$, be bounded linear operators on that space. Suppose that
$\|\varepsilon_0\|_q<\infty$ and $\sum_{j\ge0}\|A_j\|_{\rm op}<\infty$, and set
\begin{align*}
 Y_k=\sum_{j\ge0}A_j\varepsilon_{k-j}.
\end{align*}
The series converges in $L^q$, and $\Theta_{1/2,p}<\infty$ whenever
\begin{align}
 \sum_{j\ge0}\sqrt{1+j}\,\|A_j\|_{\rm op}^{\eta}<\infty .
 \label{eq:examples-linear}
\end{align}

For example, in the real-valued case take $A_j=a_j$ with
$|a_j|\lesssim(1+j)^{-\gamma}$. For fixed $h\ge0$, the centered
product $Y_kY_{k-h}-\E[Y_kY_{k-h}]$ satisfies
\eqref{eq:examples-functional} with $\eta=\kappa=1$. Thus
$\gamma>3/2$ and $\|\varepsilon_0\|_{2p}<\infty$ suffice in this case.
For $X_k=Y_k-\E Y_k$ one only needs $\|\varepsilon_0\|_p<\infty$,
and $\sigma^2=\Var(\varepsilon_0)(\sum_{j\ge0}a_j)^2$.
For the replacement estimate, see \cite[Section~3.1]{jirak:koestenberger:2024:arxiv}.
The coefficients in \eqref{eq:examples-linear} can be sparse. For
example, take $a_0=1$, $a_{2^\ell}=2^{-\ell/2}/\ell^2$ for $\ell\ge1$
and $a_j=0$ otherwise. For $X_k=Y_k-\E Y_k$ and nonconstant innovations,
\[
 \sum_{r\ge1}\sqrt r\,|a_r|=\sum_{\ell\ge1}\ell^{-2}<\infty,\qquad
 (2^\ell)^{3/2}\theta_{2^\ell,p}
   =\|\varepsilon_0-\varepsilon'_0\|_p\,2^\ell/\ell^2\longrightarrow\infty .
\]

\subsection{Functionals of augmented GARCH processes}

Write $Y_k=\varepsilon_k L_k$, where $L_k$ is positive and depends only
on innovations strictly before $k$. First consider the power transform
$H_k=L_k^{2\delta}$, $\delta>0$, and the recursion
\begin{align}
 H_k=\omega+\sum_{j\ge1}g_j(\varepsilon_{k-j})
          +\sum_{j\ge1}c_j(\varepsilon_{k-j})H_{k-j},
 \qquad \omega>0 .
 \label{eq:examples-augmented}
\end{align}
The functions $g_j,c_j$ are nonnegative. In the finite-order model
both sequences vanish after a fixed lag. For augmented models see
Duan~\cite{duan_1997} and Berkes, H\"ormann and Horv\'ath~\cite{berkes_2008_letter}.
Section~3.5 of \cite{jirak:koestenberger:2024:arxiv} gives the
finite-order GARCH calculation. We keep the lag index in the estimate
to treat infinite orders as well, following the approach to infinite-memory
recursions in Section~3.6, (32)--(35), of the same paper.

Take $\|\varepsilon_0\|_q<\infty$ with
$q\ge\max\{2,2\delta,p(\eta+\kappa)\}$, and put $v=q/(2\delta)$.
Assume
\begin{align}
 a_j=\|c_j(\varepsilon_0)\|_v,\qquad b_j=\|g_j(\varepsilon_0)\|_v,
 \qquad \rho=\sum_{j\ge1}a_j<1,\qquad \sum_{j\ge1}b_j<\infty .
 \label{eq:examples-garch-moments}
\end{align}
These conditions give a stationary causal solution with $Y_0\in L^q$.
For finite orders the dependence coefficients decay geometrically, and hence
$\Theta_{1/2,p}<\infty$.
For the infinite-order recursion \eqref{eq:examples-augmented}, the
verification of the stated moment and decay conditions is given in
Section~\ref{sec:proof-examples-infinite}.

\subsection{The case of \texorpdfstring{GARCH$(\infty,\infty)$}{infinite-order GARCH}}\label{sec:example-infinite}

The estimate \eqref{eq:examples-garch-geometric} gives geometric decay
for infinite orders whenever some $z>1$ satisfies
\begin{align*}
 \sum_{j\ge1}z^j a_j<1,\qquad \sum_{j\ge1}z^j b_j<\infty .
\end{align*}
Polynomially decaying coefficients also suffice. Suppose that, in
addition to \eqref{eq:examples-garch-moments},
\begin{align}
 a_j+b_j\lesssim(1+j)^{-\gamma},\qquad \gamma>1 .
 \label{eq:examples-garch-polynomial}
\end{align}
With $\nu=1/(2\delta)$, the dependence coefficients satisfy
\begin{align}
 \theta_{r,p}\lesssim(1+r)^{-\eta\gamma(1\wedge\nu)},\qquad
 \Theta_{1/2,p}<\infty\quad\text{if }\eta\gamma(1\wedge\nu)>3/2 .
 \label{eq:examples-garch-rate}
\end{align}

In particular, take $\delta=1$, $g_j=0$ and
$c_j(e)=\alpha_j+\beta_j e^2$ with $\alpha_j,\beta_j\ge0$.
Then \eqref{eq:examples-augmented} reads
\begin{align*}
 L_k^2=\omega+\sum_{j\ge1}\alpha_j L_{k-j}^2+
                  \sum_{j\ge1}\beta_j Y_{k-j}^2 .
\end{align*}
For example, both lag sequences can be infinite with
$\alpha_j=A(1+j)^{-\gamma}$ and $\beta_j=B(1+j)^{-\gamma}$.
Choose $A,B>0$ small enough that
\begin{align*}
 \|A+B\varepsilon_0^2\|_{q/2}\sum_{j\ge1}(1+j)^{-\gamma}<1 .
\end{align*}
Since $\nu=1/2$, \eqref{eq:examples-garch-rate} applies whenever $\eta\gamma>3$.
For the centered returns $X_k=Y_k-\E Y_k$ take $\eta=1$, $\kappa=0$ and $q=p$.
If $\E\varepsilon_0=0$ and $\E\varepsilon_0^2=1$, the returns are
martingale differences, with positive long-run variance
\begin{align*}
 \sigma^2=\E Y_0^2=\E L_0^2
          =\frac{\omega}{1-\sum_{j\ge1}(\alpha_j+\beta_j)}.
\end{align*}

For squared returns, take $q=2p$ and assume \eqref{eq:examples-garch-moments}
and \eqref{eq:examples-garch-polynomial} with $v=p$. Then $\gamma>3/2$
suffices both for $X_k=Y_k^2-\E Y_0^2$ and for $X_k=Y_k-\E Y_k$.
For squared returns the requirement $\sigma^2>0$ is a separate condition.
For instance, with Rademacher innovations every coefficient
$\alpha_j+\beta_j\varepsilon_{k-j}^2$ is deterministic, so the stationary
solution $H_k$ and hence $Y_k^2=H_k$ are constant.

A logarithmic transform is also possible. In the log-GARCH model take
$H_k=\log L_k^2$ in \eqref{eq:examples-augmented} and allow signed
coefficients. Define $a_j,b_j$ in \eqref{eq:examples-garch-moments} using
the $L^\infty$ norm. If $\sum_j a_j<1$ and $\sum_j b_j<\infty$, then $H_k$ is bounded.
For finite orders the coupled returns converge geometrically in $L^q$.
Under \eqref{eq:examples-garch-polynomial} their $L^q$ difference is
$O(r^{-\gamma})$, so $\eta\gamma>3/2$ suffices.
The proof is given in Section~\ref{sec:proof-examples-infinite}.

\subsection{Iterated random functions}

Consider the recursion $Y_k=G_{\varepsilon_k}(Y_{k-1})$, where
$(e,y)\mapsto G_e(y)$ is measurable and the state space is a separable
Banach space. Take $q$ as in the common assumptions above. Suppose that,
for some $0<\rho<1$ and all $y,z$ in the state space,
\begin{align}
 \|G_{\varepsilon_0}(0)\|_q<\infty,\qquad
 \|G_{\varepsilon_0}(y)-G_{\varepsilon_0}(z)\|_q\le\rho\|y-z\|.
 \label{eq:examples-irf}
\end{align}
Wu and Shao~\cite[Theorem~2, (4) and (6), and Remark~2]{wu_shao_iterated_2004}
give a stationary causal solution in $L^q$. Replace $\varepsilon_0$
and use the same innovations thereafter. Conditioning successively on
the past in \eqref{eq:examples-irf} yields
\[
 \|Y_r-Y_r^{(0)}\|_q\le\rho^r\|Y_0-Y_0^{(0)}\|_q,\qquad r\ge1 .
\]
By \eqref{eq:examples-transfer} this gives $\Theta_{\ad,p}<\infty$
for every $\ad\ge0$. See also
Wu~\cite[Theorem~1, (18)--(21)]{wu_2011_asymptotic_theory}.

For instance, consider the bilinear recursion in
Wu~\cite[Example~6, (29)]{wu_2011_asymptotic_theory},
\begin{align*}
 Y_k=(a+b\varepsilon_k)Y_{k-1}+c\varepsilon_k .
\end{align*}
Here \eqref{eq:examples-irf} holds if $\varepsilon_0\in L^q$ and
$\|a+b\varepsilon_0\|_q<1$. For $X_k=Y_k-\E Y_k$ take $q=p$.
For centered innovations of variance one, $\E Y_0=0$ and
$\E[Y_k\mid Y_{k-1}]=aY_{k-1}$. Taking second moments in the recursion
and iterating the conditional mean give
\[
 \E Y_0^2=(a^2+b^2)\E Y_0^2+c^2,\qquad
 \E Y_0Y_h=a^h\E Y_0^2\quad(h\ge0).
\]
Summing the covariances yields
\[
 \sigma^2=\frac{1+a}{1-a}\E Y_0^2
 =\frac{c^2(1+a)}{(1-a)(1-a^2-b^2)}>0\qquad(c\ne0).
\]

\subsection{Volterra processes}

Let the innovations be real, with $\E\varepsilon_0=0$,
$\E\varepsilon_0^2=1$ and $\varepsilon_0\in L^q$, where
$q\ge\max\{2,p(\eta+\kappa)\}$ is finite. Consider the Volterra
series with distinct lags, as in
Wu~\cite[Example~3, (14)]{wu_2011_asymptotic_theory} and
Berkes, Liu and Wu~\cite[Example~2.3, (2.16)--(2.18)]{berkes2014},
\begin{align}
 Y_k=\sum_{s\ge1}\sum_{|J|=s}a_J\prod_{j\in J}\varepsilon_{k-j}.
 \label{eq:examples-volterra}
\end{align}
Here $J$ ranges over subsets of $\{0,1,\ldots\}$ of size $s$,
so each set of lags is counted once. Put
$M_q=\sqrt{q-1}\,\|\varepsilon_0\|_q$ and assume that
\begin{align}
 \sum_{s\ge1}M_q^s\Big(\sum_{|J|=s}a_J^2\Big)^{1/2}<\infty .
 \label{eq:examples-volterra-sum}
\end{align}
For a fixed order $s$, this only requires square summability of its
coefficients.

Under \eqref{eq:examples-volterra-sum}, the series converges in $L^q$.
Moreover, $\Theta_{1/2,p}<\infty$ if, for some $\gamma$ with $\eta\gamma>3/2$,
\begin{align*}
 \sum_{s\ge1}M_q^{s-1}
 \Big(\sum_{\substack{|J|=s\\r\in J}}a_J^2\Big)^{1/2}
 \lesssim(1+r)^{-\gamma}.
\end{align*}

For a quadratic example take
\begin{align*}
 Y_k=\varepsilon_k\sum_{j\ge1}b_j\varepsilon_{k-j},\qquad
 \sum_{j\ge1}b_j^2<\infty .
\end{align*}
Here $|b_r|\lesssim(1+r)^{-\gamma}$ with $\eta\gamma>3/2$ suffices.
For $X_k=Y_k$ take $q=p$ and $\eta=1$. The sum multiplying
$\varepsilon_k$ depends only on the past, so
\[
 \E[Y_k\mid(\varepsilon_i)_{i<k}]=0,\qquad
 \sigma^2=\E Y_0^2=\sum_{j\ge1}b_j^2 .
\]
The variance is positive as soon as one $b_j$ is nonzero.

One may also add diagonal terms $\sum_{j\ge0}c_j(\varepsilon_{k-j}^2-1)$
to \eqref{eq:examples-volterra}. These form a linear process in the
centered squared innovations, so \eqref{eq:examples-linear} with
$A_j=c_j$ gives the additional coefficient condition when
$\varepsilon_0\in L^{2q}$.
The dependence estimate is classical. For an infinite series, however,
the moment bound must retain its dependence on the order $s$.
Section~\ref{sec:proof-examples-volterra} explains this correction to
\cite[(2.18)]{berkes2014} and verifies the bound used here.

\section{Approximation by finite windows}\label{sec:windows}

Throughout the proofs of the upper bounds, $(X_k)$ is centered and stationary
and has representation \eqref{eq_structure_condition}. Removing all terms whose
windows meet a fixed interval leaves a sum independent of the innovations
in that interval, by \eqref{eq:window-removal}. Projecting onto the
innovations in a block also gives, uniformly in its length,
\[
 \|S_I-\E[S_I\mid\sigma(\varepsilon_i:i\in I)]\|_p\lesssim1
 \qquad\text{if }p\ge2,\ \Theta_{1/2,p}<\infty
\]
by \eqref{eq:boundary}. For indicators, the size of this difference
becomes the random width in Lemma~\ref{lem:concentration}.

For two independent halves of an i.i.d.\ sum,
Mattner~\cite[Corollary~3.3, p.~71]{mattner:2024:convolution} obtains
\[
 d_{\mathrm K}(S_{2m},\sigma\sqrt{2m}\,Z)
 \le \sqrt{2/\pi}\,
      \frac{\W_1(S_m,\sigma\sqrt m\,Z)}{\sigma\sqrt m}.
\]
We apply the corresponding convolution inequality to pairs of
independent projected blocks in \eqref{eq:uniform-gaussian-blocks}.

For a set $A\subset\Z$ write $\mathcal F_A=\sigma(\varepsilon_i:i\in A)$.
In a subscript of $\mathcal F$, an interval denotes its integer points.
For $m\ge1$, set
\begin{align*}
 X_{k,m}=\E[X_k\mid\varepsilon_{k+m-1},\ldots,\varepsilon_{k-m+1}],
 \qquad S_{I,m}=\sum_{k\in I}X_{k,m}.
\end{align*}
Thus $m$ is the first omitted lag. For any function $V$ of the innovations,
$V^{(i)}$ denotes replacement of the single innovation $\varepsilon_i$,
and $\Delta_iV=V-V^{(i)}$. Different replacement indices use independent
copies.

The estimate for a single lag will also be used in the dyadic sum of
Section~\ref{sec:dyadic}.

\begin{lem}[Approximation of a variable and of an interval sum]
\label{lem:window}
Suppose that $2\le p<\infty$ and $\|X_0\|_p<\infty$. For $m\ge1$,
\begin{align}
 \sup_k\|X_k-X_{k,m}\|_p
 &\le \sqrt{p-1}\,
       \Big(\sum_{r\ge m}\theta_{r,p}^2\Big)^{1/2}, \label{eq:point}\\
 \|S_I-S_{I,m}\|_p
 &\le 3\sqrt{(p-1)|I|}\sum_{r\ge m}\theta_{r,p}. \label{eq:interval}
\end{align}
Resampling one innovation gives, for every $i,k$,
\begin{align}
 \|\Delta_iX_k\|_p\le2\theta_{|i-k|,p}. \label{eq:one-replacement}
\end{align}
If $\Theta_{\ad,p}<\infty$, the right sides of
\eqref{eq:point} and \eqref{eq:interval} are, respectively,
$O(m^{-\ad})$ and $O(\sqrt{|I|}\,m^{-\ad})$.
Under the same condition the interval sum itself satisfies
\begin{align}
 \|S_I\|_p\lesssim\sqrt{|I|}. \label{eq:interval-moment}
\end{align}
\end{lem}

\begin{proof}
We use the inequality
\begin{align}
 \Big\|\sum_\nu D_\nu\Big\|_p^2\le(p-1)\sum_\nu\|D_\nu\|_p^2
 \label{eq:mart}
\end{align}
for martingale differences. To recall its proof, let $M$ be the preceding
partial sum and $D$ the next difference. For $\delta>0$, the function
$t\mapsto(\delta+\E|M+tD|^p)^{2/p}$ has derivative zero at $t=0$.
Its second derivative is bounded above by
\begin{align*}
 2(p-1)(\delta+\E|M+tD|^p)^{2/p-1}\E[|M+tD|^{p-2}D^2]
 \le 2(p-1)\|D\|_p^2
\end{align*}
by H\"older's inequality. Taylor's formula at $t=1$, followed by
$\delta\downarrow0$ and iteration, proves \eqref{eq:mart}.

For fixed $k$ and $r\ge1$, let $J=[k-r,k+r]\cap\Z$. The two copied
innovations in $X_k^{(r,')}$ are independent of $\mathcal F_J$, so
$\E[X_k^{(r,')}\mid\mathcal F_J]=X_{k,r}$. Subtracting gives
\begin{align}
 X_{k,r+1}-X_{k,r}
 =\E[X_k-X_k^{(r,')}\mid\mathcal F_{[k-r,k+r]}],
 \qquad
 \|X_{k,r+1}-X_{k,r}\|_p\le\theta_{r,p}.
 \label{eq:shell}
\end{align}
The differences $X_{k,r+1}-X_{k,r}$ form a martingale difference sequence in $r$. Since the
increasing windows generate all innovations, $X_{k,m}\to X_k$
in $L^p$. Summing \eqref{eq:shell} over $r\ge m$ in \eqref{eq:mart}
proves \eqref{eq:point}.

To sum over $k$, reveal the two endpoints separately. After adding
$\varepsilon_{k+r}$ the conditional expectation is
\begin{align*}
 M_{k,r}=\E[X_k\mid\varepsilon_{k+r},\ldots,\varepsilon_{k-r+1}].
\end{align*}
Integrating out the new endpoint in each conditional expectation gives
\begin{align}
 \E\big[M_{k,r}-X_{k,r}\mid\mathcal F_{(-\infty,k+r-1]}\big]&=0,\nonumber\\
 \E\big[X_{k,r+1}-M_{k,r}\mid\mathcal F_{[k-r+1,\infty)}\big]&=0.
 \label{eq:window-martingales}
\end{align}
For fixed $r$ the first difference is a martingale difference in increasing
order of $k$, the second in decreasing order. Conditional contraction in
\eqref{eq:shell} gives
\[
 \begin{aligned}
 \|M_{k,r}-X_{k,r}\|_p
 &=\big\|\E[X_{k,r+1}-X_{k,r}\mid\mathcal F_{[k-r+1,k+r]}]\big\|_p
 \le\theta_{r,p},\\
 \|X_{k,r+1}-M_{k,r}\|_p
 &\le\|X_{k,r+1}-X_{k,r}\|_p+\|M_{k,r}-X_{k,r}\|_p
 \le 2\theta_{r,p}.
 \end{aligned}
\]
Apply \eqref{eq:mart} once in each order. This gives
\begin{align}
 \|S_{I,r+1}-S_{I,r}\|_p
 &\le \Big\|\sum_{k\in I}(M_{k,r}-X_{k,r})\Big\|_p
     +\Big\|\sum_{k\in I}(X_{k,r+1}-M_{k,r})\Big\|_p\nonumber\\
 &\le 3\sqrt{(p-1)|I|}\,\theta_{r,p}. \label{eq:one-shell-sum}
\end{align}
Summing \eqref{eq:one-shell-sum} over $r\ge m$ proves \eqref{eq:interval}.

For \eqref{eq:one-replacement}, suppose $i\ne k$ and condition on all
innovations except the pair at distance $|i-k|$ from $k$. Let $M$ be
the conditional mean of $X_k$. The triangle inequality and conditional
Jensen give $\|\Delta_iX_k\|_p\le2\|X_k-M\|_p\le2\theta_{|i-k|,p}$.
At $i=k$ use $2\|X_k\|_p$. For $\ell\ge r\ge1$ we have $\ell^\ad\ge r^\ad$, so
\begin{align}
 \sum_{\ell\ge r}\theta_{\ell,p}
 \mathrel{\le} r^{-\ad}\sum_{\ell\ge r}\ell^\ad\theta_{\ell,p}
 \le r^{-\ad}\Theta_{\ad,p}.
 \label{eq:envelope}
\end{align}
Since $(\sum_{\ell\ge r}\theta_{\ell,p}^2)^{1/2}\le\sum_{\ell\ge r}\theta_{\ell,p}$,
\eqref{eq:envelope} bounds both tails in \eqref{eq:point} and \eqref{eq:interval}.
Finally $S_{I,1}$ is a sum of independent centered variables with
$L^p$ norms at most $\|X_0\|_p$. Apply \eqref{eq:mart} to this sum
and \eqref{eq:interval} to $S_I-S_{I,1}$.
\end{proof}

For a causal process, we proved the weighted covariance estimate below
in joint work with K\"ostenberger~\cite[Lemma~15 and its proof, (39)]{jirak:koestenberger:2024:arxiv}.
We give the projection argument for the two-sided coefficients in
\eqref{eq:dependence}.

\begin{lem}[Variance]\label{lem:variance}
If $\|X_0\|_2<\infty$, then for any $h\in\Z$,
\begin{align}
 |\E X_0X_h|\le\sum_{i\in\Z}\theta_{|i|,2}\theta_{|h-i|,2}.
 \label{eq:cov}
\end{align}
If $\Theta_{\ad,2}<\infty$ for $\ad\ge0$ and $N=|I|$, then
\begin{align}
 \sum_{h\in\Z}(1+|h|)^\ad|\E X_0X_h|
 &\lesssim_{\ad} \Theta_{0,2}\Theta_{\ad,2}, \label{eq:weighted-covariances}\\
 |\Var S_I-N\sigma^2|
 &\lesssim N^{(1-\ad)_+}\Theta_{0,2}\Theta_{\ad,2}.
 \label{eq:var}
\end{align}
\end{lem}

\begin{proof}
Let $\mathcal P_iV=\E[V\mid\mathcal F_{(-\infty,i]}]
-\E[V\mid\mathcal F_{(-\infty,i-1]}]$. The remote past is trivial,
so $X_k=\sum_i\mathcal P_iX_k$ in $L^2$. For $i\ne k$ the paired
replacement removes $\varepsilon_i$. Hence
\[
 \mathcal P_iX_k^{(|k-i|,')}=0,\qquad
 \|\mathcal P_i X_k\|_2
 =\|\mathcal P_i(X_k-X_k^{(|k-i|,')})\|_2\le\theta_{|i-k|,2}.
\]
At $i=k$ use $\|\mathcal P_kX_k\|_2\le\|X_k\|_2=\theta_{0,2}$.
Orthogonality now gives
\begin{align*}
 |\E X_0X_h|
 &=\Big|\sum_{i\in\Z}\E\big[(\mathcal P_iX_0)(\mathcal P_iX_h)\big]\Big|\\
 &\le\sum_{i\in\Z}\|\mathcal P_iX_0\|_2\,\|\mathcal P_iX_h\|_2
 \le\sum_{i\in\Z}\theta_{|i|,2}\theta_{|h-i|,2},
\end{align*}
which proves \eqref{eq:cov}.

Multiply \eqref{eq:cov} by $(1+|h|)^\ad$, use
$(1+|h|)^\ad\lesssim_{\ad}(1+|i|)^\ad+(1+|h-i|)^\ad$, and sum over $h$.
This proves \eqref{eq:weighted-covariances}, in particular absolute
convergence of $\sum_h\E X_0X_h$. Stationarity gives the identity
\begin{align}
 N\sigma^2-\Var S_I=\sum_{h\in\Z}(N\wedge |h|)\E X_0X_h .
 \label{eq:variance-identity}
\end{align}
Put $a=\ad\wedge1$. For $h\ne0$, $N\wedge |h|\le N^{1-a}|h|^a$.
Apply \eqref{eq:weighted-covariances} at exponent $a$ to get
\[
 |\Var S_I-N\sigma^2|
 \le N^{1-a}\sum_{h\ne0}|h|^a|\E X_0X_h|
 \lesssim N^{(1-\ad)_+}\Theta_{0,2}\Theta_{\ad,2},
\]
using $\Theta_{a,2}\le\Theta_{\ad,2}$.
\end{proof}

We use the variance estimate \eqref{eq:var} to pass from $\sigma\sqrt n$ to the exact standard
deviation $s_n$ in each of the three bounds. If
$\Theta_{1/2,2}<\infty$ and $\sigma^2>0$, then
\begin{align}
 |s_n-\sigma\sqrt n|
 =\frac{|s_n^2-n\sigma^2|}{s_n+\sigma\sqrt n}\lesssim1,
 \qquad
 \frac{s_n}{\sigma\sqrt n}=1+O(n^{-1/2}).
 \label{eq:variance-normalization}
\end{align}
Put $u=s_n/(\sigma\sqrt n)$. For large $n$, $1/2\le u\le2$, so the
mean value theorem gives $|\Phi(ux)-\Phi(x)|\le |u-1|\,|x|\,\phi(x/2)$.
Since $\P(S_n\le s_n x)=F_n(ux)$, it follows that
\begin{align}
 \big|\P(S_n\le s_n x)-\Phi(x)\big|
 \le |F_n(ux)-\Phi(ux)|+C n^{-1/2}|x|\exp(-x^2/8).
 \label{eq:gaussian-scale}
\end{align}

\section{The dyadic decomposition and the Wasserstein bound}\label{sec:dyadic}

Fix $2\le p<\infty$ with $\Theta_{0,p}<\infty$ and a finite interval
$I$ of length $N\ge1$. For $j=1,2,4,\ldots$, partition $I$ from its
left endpoint into blocks of length $j$, shortening the last block as
needed. Write $\mathcal B_j$ for this partition. For $B\in\mathcal B_j$
enlarge the block to $J_{B,j}=[\min B-2j,\max B+2j]\cap\Z$.
For $k\in B$, put
\begin{align}
 Y_{k,1}=X_{k,2},\qquad
 Y_{k,j}=X_{k,2j}-X_{k,j}\quad(j\ge2),\qquad
 J_{k,j}=J_{B,j} .
 \label{eq:dyadic-increments}
\end{align}
Each $Y_{k,j}$ uses only innovations in $J_{k,j}$. Throughout this
section $j$ and $\ell$ range over dyadic scales, and the lag index $r$
ranges over integers. The finite sums telescope, and
\eqref{eq:point} gives
\begin{align*}
 \sum_{\ell\le j}Y_{k,\ell}=X_{k,2j}\longrightarrow X_k
 \qquad\text{in }L^p \quad (j\to\infty).
\end{align*}

For a finite interval $B$, write $Y_{B,j}=\sum_{k\in B}Y_{k,j}$.
Put $a_{1,p}=\theta_{0,p}+\theta_{1,p}$ and
$a_{j,p}=\sum_{r=j}^{2j-1}\theta_{r,p}$ for dyadic $j\ge2$, so that
$\sum_ja_{j,p}=\Theta_{0,p}$. We also write $b_j=j\wedge N$.

There are two ways to remove from $S_I$ its dependence on the
innovations in a set $J$. One may delete every dyadic term whose
window meets $J$, or one may take the conditional expectation given
the remaining innovations. The first operation is linear in the dyadic
terms, which is needed to regroup products of windows. The second
changes $S_I$ by $O(\sqrt{|J|})$ without any decay of the coefficients,
whereas the first involves all larger scales. For $\ad=1/2$ the two are
of the same size. The following lemma records both.

\begin{lem}[Summing the scales]\label{lem:dyadic}
Let $0\le\ad\le1/2$. The dyadic increments satisfy, for every finite
consecutive interval $B$,
\begin{align}
 \sum_j j^{\ad}a_{j,p}\le\Theta_{\ad,p},\qquad
 \Big\|\sum_{k\in B}Y_{k,j}\Big\|_p
 \mathrel{\lesssim}\sqrt{|B|}\,a_{j,p}.
 \label{eq:dyadic-sum}
\end{align}
Given a nonempty finite consecutive interval $J$, collect the dyadic terms of $S_I$ whose
innovation windows meet $J$. For $0<t\le\infty$, their sum over
scales $\ell\le t$ is
\begin{align}
 T_{J,t}=\sum_{\ell\le t}\ \sum_{\substack{u\in I\\
           J_{u,\ell}\cap J\ne\varnothing}}Y_{u,\ell}.
 \label{eq:intersect}
\end{align}
We suppress $I$ in $T_{J,t}$ since $I$ is fixed. Uniformly in $I,J,t$,
\begin{align}
 \|T_{J,t}\|_p\lesssim\sum_{\ell\le t}\sqrt{(|J|+\ell)\wedge N}\;a_{\ell,p},
 \qquad
 S_I-T_{J,\infty}\ \text{is $\mathcal F_{\Z\setminus J}$-measurable}.
 \label{eq:window-removal}
\end{align}
In particular, $S_I-T_{J,\infty}$ is independent of $\mathcal F_J$.
For every nonempty finite set $J\subset\Z$,
\begin{align}
 \big\|S_I-\E[S_I\mid\mathcal F_{\Z\setminus J}]\big\|_p
 \lesssim\sqrt{|J|\wedge N} .
 \label{eq:window-projection}
\end{align}
If $\Theta_{\ad,p}<\infty$, then furthermore
\begin{align}
 \|T_{J,t}\|_p\lesssim\sqrt{|J|\wedge N}+N^{1/2-\ad},\qquad
 \|S_I-\E[S_I\mid\mathcal F_I]\|_p\lesssim N^{1/2-\ad} .
 \label{eq:boundary}
\end{align}
The constants in \eqref{eq:dyadic-sum}--\eqref{eq:window-projection}
depend only on $p$ and $\Theta_{0,p}$, and those in
\eqref{eq:boundary} only on $p$ and $\Theta_{\ad,p}$. For $\ad=1/2$
the two bounds in \eqref{eq:boundary} are $O(\sqrt{|J|\wedge N})$ and
$O(1)$.
\end{lem}

\begin{proof}
The dyadic lag intervals $[j,2j)$ are disjoint, and $j^{\ad}\le r^{\ad}$
on each interval. Thus
\[
 \sum_jj^{\ad}a_{j,p}
 =a_{1,p}+\sum_{j\ge2}\sum_{r=j}^{2j-1}j^{\ad}\theta_{r,p}
 \le\theta_{0,p}+\sum_{r\ge1}r^{\ad}\theta_{r,p}.
\]
For $j\ge2$ telescope over $j\le r<2j$ and apply \eqref{eq:one-shell-sum}.
This gives
\begin{align}
 \|Y_{B,j}\|_p\lesssim\sqrt{|B|}\sum_{r=j}^{2j-1}\theta_{r,p}
      =\sqrt{|B|}\,a_{j,p}. \label{eq:scale-moment}
\end{align}
At $j=1$, the variables $X_{k,1}$ are independent. Using \eqref{eq:mart}
for their sum and \eqref{eq:one-shell-sum} at $r=1$ gives
\begin{align}
 \|Y_{B,1}\|_p\le \|S_{B,1}\|_p+\|S_{B,2}-S_{B,1}\|_p
       \lesssim\sqrt{|B|}\,a_{1,p}. \label{eq:scale-one}
\end{align}
This proves \eqref{eq:dyadic-sum}.

At scale $\ell$, the blocks whose enlarged windows meet $J$ form a
consecutive interval of indices in $I$, if any. Each such block contains
an index within $2\ell$ of $J$ and has length at most $\ell$. Their union
therefore has at most $\min\{N,|J|+6\ell\}$ indices. Applying
\eqref{eq:dyadic-sum} to this union at each scale gives
\begin{align*}
 \|T_{J,t}\|_p
 \lesssim\sum_{\ell\le t}\sqrt{\min\{N,|J|+6\ell\}}\,a_{\ell,p}
 \le\sqrt6\sum_{\ell\le t}\sqrt{(|J|+\ell)\wedge N}\;a_{\ell,p}.
\end{align*}
The terms left after the removal are precisely those with windows disjoint from $J$. Thus
\[
 S_I-T_{J,\infty}
 =\sum_\ell\ \sum_{\substack{B\in\mathcal B_\ell\\J_{B,\ell}\cap J=\varnothing}}
      Y_{B,\ell}.
\]
The sum is $\mathcal F_{\Z\setminus J}$-measurable, hence independent
of $\mathcal F_J$. This proves \eqref{eq:window-removal}.

For \eqref{eq:window-projection}, enumerate $J=\{i_1<\cdots<i_m\}$ and
let $\mathcal G_k$ be generated by $\mathcal F_{\Z\setminus J}$ and
$\varepsilon_{i_1},\ldots,\varepsilon_{i_k}$. Then
$\E[S_I\mid\mathcal G_k]$, $0\le k\le m$, is a martingale from
$\E[S_I\mid\mathcal F_{\Z\setminus J}]$ to $S_I$. Since $S_I^{(i_k)}$
does not depend on $\varepsilon_{i_k}$, integrating out the copy gives
$\E[S_I^{(i_k)}\mid\mathcal G_k]=\E[S_I\mid\mathcal G_{k-1}]$. The
$k$th martingale difference is therefore
$\E[\Delta_{i_k}S_I\mid\mathcal G_k]$. By \eqref{eq:one-replacement},
$\|\Delta_iS_I\|_p\le2\sum_{u\in I}\theta_{|u-i|,p}\le4\Theta_{0,p}$ for
every $i$. Conditional Jensen and \eqref{eq:mart} give
\begin{align*}
 \big\|S_I-\E[S_I\mid\mathcal F_{\Z\setminus J}]\big\|_p
 \le\sqrt{p-1}\,\Big(\sum_{i\in J}\|\Delta_iS_I\|_p^2\Big)^{1/2}
 \le4\sqrt{(p-1)|J|}\;\Theta_{0,p}.
\end{align*}
The left side is also at most $2\|S_I\|_p\lesssim\sqrt N$ by
\eqref{eq:interval-moment}.

Now let $\Theta_{\ad,p}<\infty$. Since
$\sqrt{(|J|+\ell)\wedge N}\le\sqrt{|J|\wedge N}+\sqrt{b_\ell}$ and
$\sqrt{b_\ell}\le N^{1/2-\ad}\ell^{\ad}$, the first bound in
\eqref{eq:boundary} follows from \eqref{eq:window-removal} and
\eqref{eq:dyadic-sum}. For the second,
$Y_{k,j}=\E[Y_{k,j}\mid\mathcal F_I]$ whenever
$J_{k,j}\subseteq I$. At each scale, at most three blocks at
either endpoint have $J_{B,j}\nsubseteq I$. Sum the increments in each
such block before applying the triangle inequality. By conditional
contraction and \eqref{eq:dyadic-sum},
\begin{align*}
 \|S_I-\E[S_I\mid\mathcal F_I]\|_p
 &\le 2\sum_j\sum_{\substack{B\in\mathcal B_j\\J_{B,j}\nsubseteq I}}\|Y_{B,j}\|_p\\
 &\lesssim \sum_j\sqrt{b_j}\,a_{j,p}\lesssim N^{1/2-\ad}\,\Theta_{\ad,p}.
\end{align*}
\end{proof}

For integrable real $V,W$ with distribution functions $F_V,F_W$, the
one-dimensional formula of Vallender~\cite[theorem, (2)]{vallender:1974}
gives the last equality in
\begin{align}
 \W_1(V,W)=\sup_{\Lip(h)\le1}|\E h(V)-\E h(W)|
          =\int_\R|F_V(t)-F_W(t)|\,\dd t . \label{eq:wasserstein-duality}
\end{align}
Every coupling satisfies $|\E h(V)-\E h(W)|\le\E|V'-W'|$ for
$\Lip(h)\le1$. For the reverse inequalities, take a uniform $U$ on
$(0,1)$ and put $V'=F_V^{-1}(U)$, $W'=F_W^{-1}(U)$. At each $t$ the
events $\{V'\le t\}$ and $\{W'\le t\}$ are nested. Hence
\[
 \E|V'-W'|
 =\int_\R\E\big|\ind_{\{V'\le t\}}-\ind_{\{W'\le t\}}\big|\,\dd t
 =\int_\R|F_V-F_W|\,\dd t .
\]
The same value is attained by a Lipschitz test. Indeed,
$h(u)=\int_0^u\operatorname{sgn}(F_W(t)-F_V(t))\,\dd t$ satisfies
\[
 \E h(V)-\E h(W)=\int_\R h'(t)(F_W(t)-F_V(t))\,\dd t
                 =\int_\R|F_V-F_W|\,\dd t .
\]

For the Gaussian law we also need the Lipschitz-test estimates for
Stein's equation~\cite[Lemma~2.4, (2.13)]{chen_book_stein_2011}. We include a proof to record the scaling.

\begin{lem}[Gaussian Stein equation]\label{lem:stein}
Given $v>0$ and a $1$-Lipschitz $h$, there is a differentiable $f$
such that
\begin{align}
 v^2 f'(x)-xf(x)=h(x)-\E h(vZ),\qquad
 \|f'\|_\infty\le C/v,\qquad \Lip(f')\le C/v^2 .
 \label{eq:stein-equation}
\end{align}
\end{lem}

\begin{proof}
First take $v=1$ and write $q(x)=h(x)-\E h(Z)$. Multiplication of
\eqref{eq:stein-equation} by $e^{-x^2/2}$ gives the solution
\begin{align}
 g(x)=e^{x^2/2}\int_{-\infty}^x q(y)e^{-y^2/2}\,\dd y
     =-e^{x^2/2}\int_x^\infty q(y)e^{-y^2/2}\,\dd y .
 \label{eq:stein-solution}
\end{align}
The two expressions for $g(x)$ in \eqref{eq:stein-solution} agree since
$\E q(Z)=0$. For $x\ge0$ substitute $y=x+u$ in the integral over
$[x,\infty)$. Since $|q(x+u)|\le x+u+\E|Z|$, $g$ is bounded on $[0,\infty)$. For $x\ge1$ we can also estimate $g'=q+xg$ by subtracting
$q(x)$ inside the integral. Integration of the derivative of
$e^{-xu-u^2/2}$ gives
\begin{align*}
 1-x\int_0^\infty e^{-xu-u^2/2}\,\dd u
 =\int_0^\infty u e^{-xu-u^2/2}\,\dd u\le x^{-2}.
\end{align*}
As $|q(x+u)-q(x)|\le u$, we obtain $|g'(x)|\le
(|q(x)|+x)x^{-2}$. On $[0,1]$, $g'=q+xg$ is bounded directly.
Reflection gives the same estimates on the negative half-line.
Thus $g$, $g'$ and $xg'(x)$ are bounded. The locally absolutely
continuous function $g'$ has derivative $q'+g+xg'$ almost everywhere,
so $g'$ is Lipschitz with an absolute constant. For general $v$, use
$u\mapsto h(vu)/v$ in \eqref{eq:stein-solution} and take $f(x)=g(x/v)$.
\end{proof}

\begin{proof}[Proof of Theorem~\ref{thm:wasserstein}]
Put $s=\min\{p,3,2+2\ad\}$ and $\beta=s/2-1$. Then $2<s\le3$, the
exponent $\beta$ equals $\zeta$ in \eqref{eq:zeta}, and
$\Theta_{\beta,s}\le\Theta_{\ad,p}<\infty$. We use
Lemma~\ref{lem:dyadic} with $(s,\beta)$ in place of $(p,\ad)$. The
covariance series converges absolutely by \eqref{eq:weighted-covariances}.
Suppose its sum is positive and put $S=S_I$, $N=|I|$ and $v=\sigma\sqrt N$.
Write $\sum_{j,B}$ for $\sum_j\sum_{B\in\mathcal B_j}$. At each scale,
\eqref{eq:dyadic-sum} gives
\begin{align}
 |\mathcal B_j|\le 2N/b_j,\qquad
 \|Y_{B,j}\|_s\lesssim\sqrt{b_j}\,a_{j,s},\qquad
 \sum_jb_j^{\beta}a_{j,s}\le\Theta_{\beta,s}.
 \label{eq:stein-counting}
\end{align}
For a $1$-Lipschitz $h$, apply \eqref{eq:stein-equation} at $S$ and use
$S=\sum_{j,B}Y_{B,j}$. Since $\E S^2=\sum_{j,B}\E[Y_{B,j}S]$,
\begin{align}
 \E h(vZ)-\E h(S)
 &=(\Var S-v^2)\E f'(S)\nonumber\\
 &\quad+\sum_{j,B}\big(\E[Y_{B,j} f(S)]
                 -\E[Y_{B,j}S]\,\E f'(S)\big). \label{eq:stein-dyadic}
\end{align}
The variance estimate \eqref{eq:var} at exponent $\beta$ gives
\begin{align}
 |(\Var S-v^2)\E f'(S)|\lesssim N^{1-\beta}\,\|f'\|_\infty
 \lesssim N^{1/2-\beta} .
 \label{eq:stein-variance}
\end{align}

\smallskip
\noindent\textit{Removing a window.}
In each summand write $J=J_{B,j}$ and
\begin{align}
 U_J=\E[S\mid\mathcal F_{\Z\setminus J}],\qquad
 \widetilde T_J=S-U_J,\qquad
 G_J=\E[T_{J,\infty}\mid\mathcal F_{\Z\setminus J}].
 \label{eq:stein-projection}
\end{align}
The centered variable $Y_{B,j}$ is $\mathcal F_J$-measurable, hence
independent of $\mathcal F_{\Z\setminus J}$. Moreover $S-T_{J,\infty}$
is $\mathcal F_{\Z\setminus J}$-measurable by \eqref{eq:window-removal},
so that $\widetilde T_J=T_{J,\infty}-G_J$. Therefore
\begin{align}
 \E[Y_{B,j}f(S)]
 &=\E\big[Y_{B,j}\big(f(S)-f(U_J)\big)\big],\nonumber\\
 \E[Y_{B,j}S]&=\E[Y_{B,j}\widetilde T_J]=\E[Y_{B,j}T_{J,\infty}].
 \label{eq:stein-remove}
\end{align}
Since $|J|\le5j$, \eqref{eq:window-projection} and
\eqref{eq:window-removal} give
\begin{align}
 \|\widetilde T_J\|_s\lesssim\sqrt{b_j},\qquad
 \|G_J\|_2\le\|T_{J,\infty}\|_2
 \lesssim\sum_\ell\sqrt{b_{j\vee\ell}}\;a_{\ell,2}.
 \label{eq:stein-sizes}
\end{align}
The size of $\widetilde T_J$ does not involve the larger scales. We use
it in the two steps below that rely on H\"older continuity of $f'$.
The products of windows are regrouped in terms of $T_{J,\infty}$, and
the difference $G_J$ is treated separately.

\smallskip
\noindent\textit{The Taylor remainder.}
Put $\alpha=s-2=2\beta$. The derivative of the Stein solution satisfies
\[
 |f'(u)-f'(w)|
 \le \min\{2\|f'\|_\infty,\Lip(f')|u-w|\}
 \le C v^{-1-\alpha}|u-w|^\alpha
\]
by \eqref{eq:stein-equation} and $\min(a,b)\le a^{1-\alpha}b^\alpha$.
At $\alpha=1$ use the Lipschitz bound directly. Integrating along the
segment from $z-T$ to $z$ gives
\begin{align}
 |f(z)-f(z-T)-T f'(z)|
 &\le |T|\int_0^1|f'(z-uT)-f'(z)|\,\dd u
 \lesssim v^{1-s}|T|^{s-1}. \label{eq:stein-remainder}
\end{align}
Apply \eqref{eq:stein-remainder} with $z=S$ and $T=\widetilde T_J$ in
\eqref{eq:stein-remove}. H\"older's inequality and
\eqref{eq:stein-sizes} give
\begin{align}
 \big|\E[Y_{B,j}f(S)]-\E[Y_{B,j}\widetilde T_Jf'(S)]\big|
 &\lesssim v^{1-s}\|Y_{B,j}\|_s\|\widetilde T_J\|_s^{s-1}\nonumber\\
 &\lesssim v^{1-s}b_j^{(s-1)/2}\|Y_{B,j}\|_s . \label{eq:taylor}
\end{align}
By \eqref{eq:stein-remove} and $\widetilde T_J=T_{J,\infty}-G_J$, the
linear term leaves
\begin{align}
 \E[Y_{B,j}\widetilde T_Jf'(S)]-\E[Y_{B,j}S]\,\E f'(S)
 =\Cov(Y_{B,j}T_{J,\infty},f'(S))-\E[Y_{B,j}G_Jf'(S)].
 \label{eq:stein-covariance}
\end{align}

\smallskip
\noindent\textit{The correction.}
Both $G_J$ and $f'(U_J)$ are $\mathcal F_{\Z\setminus J}$-measurable,
and $Y_{B,j}$ is centered and independent of that sigma-field. Hence
$\E[Y_{B,j}G_Jf'(U_J)]=0$, and the Lipschitz bound in
\eqref{eq:stein-equation} gives
\begin{align}
 \big|\E[Y_{B,j}G_Jf'(S)]\big|
 =\big|\E\big[Y_{B,j}G_J\big(f'(S)-f'(U_J)\big)\big]\big|
 \lesssim v^{-2}\,\E|Y_{B,j}G_J\widetilde T_J| .
 \label{eq:stein-correction}
\end{align}
The three factors need not have third moments. Instead, condition on
$\mathcal F_{\Z\setminus J}$. The Cauchy--Schwarz inequality and the
independence of $Y_{B,j}$ give
\[
 \E\big[|Y_{B,j}\widetilde T_J|\mid\mathcal F_{\Z\setminus J}\big]
 \le\|Y_{B,j}\|_2\,
    \E\big[\widetilde T_J^{\,2}\mid\mathcal F_{\Z\setminus J}\big]^{1/2}.
\]
Multiply by $|G_J|$ and apply the Cauchy--Schwarz inequality once more.
By \eqref{eq:dyadic-sum} at order two and \eqref{eq:stein-sizes},
\begin{align}
 \E|Y_{B,j}G_J\widetilde T_J|
 \le\|Y_{B,j}\|_2\,\|G_J\|_2\,\|\widetilde T_J\|_2
 \lesssim b_j\,a_{j,2}\sum_\ell\sqrt{b_{j\vee\ell}}\;a_{\ell,2} .
 \label{eq:stein-triple}
\end{align}
Sum \eqref{eq:stein-correction} over the at most $2N/b_j$ blocks at
each scale, and use $v^2=\sigma^2N$ and
$\sqrt{b_{j\vee\ell}}\le\sqrt{b_j}+\sqrt{b_\ell}$. Since
$\sum_ja_{j,2}=\Theta_{0,2}$ and $\sqrt{b_\ell}\le N^{1/2-\beta}\ell^\beta$,
\begin{align}
 \sum_{j,B}\big|\E[Y_{B,j}G_Jf'(S)]\big|
 \lesssim\sum_j\sum_\ell a_{j,2}\,a_{\ell,2}
          \big(\sqrt{b_j}+\sqrt{b_\ell}\big)
 =2\,\Theta_{0,2}\sum_\ell\sqrt{b_\ell}\,a_{\ell,2}
 \lesssim N^{1/2-\beta}.
 \label{eq:stein-correction-sum}
\end{align}

\smallskip
\noindent\textit{Regrouping the products.}
In the covariance in \eqref{eq:stein-covariance}, $T_{J,\infty}$
includes windows larger than $J$.
Group each pair of intersecting windows by its larger scale.
All products may be rearranged in $L^{s/2}$, since \eqref{eq:stein-counting}
gives $\sum_{j,B}\|Y_{B,j}\|_s\lesssim N\sum_j a_{j,s}<\infty$.
Expanding \eqref{eq:intersect} yields
\begin{align}
 &\sum_{j,B}Y_{B,j}\big(T_{J_{B,j},\infty}-T_{J_{B,j},j}\big)\nonumber\\
 &\quad=\sum_{j<\ell}\ \sum_{\substack{B\in\mathcal B_j,\ C\in\mathcal B_\ell\\
                            J_{B,j}\cap J_{C,\ell}\ne\varnothing}}
                         Y_{B,j}Y_{C,\ell}
 =\sum_{\ell,C}Y_{C,\ell}T_{J_{C,\ell},\ell/2}. \label{eq:window-pair-exchange}
\end{align}
Indeed $j<\ell$ is equivalent to $j\le\ell/2$ at dyadic scales.
Including the terms at scales at most $j$ gives, with $J=J_{B,j}$,
\begin{align}
 \sum_{j,B} Y_{B,j}T_{J,\infty}=\sum_{j,B}V_{B,j},\qquad
 V_{B,j}=Y_{B,j}\big(T_{J,j}+T_{J,j/2}\big). \label{eq:regroup}
\end{align}
Here $T_{J,1/2}=0$. At equal scales each square is counted once and
each pair of distinct intersecting blocks twice. Only scales at most
$j$ enter $V_{B,j}$, so \eqref{eq:window-removal} gives
\begin{align}
 \|T_{J,j}\|_s+\|T_{J,j/2}\|_s
 \lesssim\sqrt{b_j}\sum_{\ell\le j}a_{\ell,s}\lesssim\sqrt{b_j} .
 \label{eq:stein-small-scales}
\end{align}
Every window in $V_{B,j}$ meets $J$ and has length
at most $5j$. Thus $V_{B,j}$ is measurable with respect to the
innovations in $K=[\min B-7j,\max B+7j]\cap\Z$, and it is independent
of $U_K=\E[S\mid\mathcal F_{\Z\setminus K}]$.
Taking covariances in \eqref{eq:regroup} gives
\begin{align}
 \sum_{j,B}\Cov(Y_{B,j}T_{J,\infty},f'(S))
  =\sum_{j,B}\Cov\big(V_{B,j},f'(S)-f'(U_K)\big).
 \label{eq:regroup-covariance}
\end{align}
Both $J$ and $K$ in this sum correspond to $(B,j)$. Apply the
H\"older bound for $f'$ with $\alpha=s-2$ and use exponents
$s,s,s/\alpha$. Since $|K|\le15j$, \eqref{eq:window-projection} gives
$\|S-U_K\|_s\lesssim\sqrt{b_j}$. Together with
\eqref{eq:stein-small-scales},
\begin{align}
 &\big|\Cov\big(V_{B,j},f'(S)-f'(U_K)\big)\big|\nonumber\\
 &\quad\lesssim v^{-1-\alpha}\|Y_{B,j}\|_s
       \big(\|T_{J,j}\|_s+\|T_{J,j/2}\|_s\big)\|S-U_K\|_s^\alpha
 \lesssim v^{1-s}b_j^{(s-1)/2}\|Y_{B,j}\|_s . \label{eq:stein-covariance-bound}
\end{align}

\smallskip
\noindent\textit{Conclusion.}
The Taylor and covariance errors have the same bound. By
\eqref{eq:stein-counting},
\[
 \sum_{B\in\mathcal B_j} b_j^{(s-1)/2}\|Y_{B,j}\|_s
       \lesssim N b_j^{(s-2)/2}a_{j,s}=N b_j^{\beta}a_{j,s}.
\]
Insert this estimate, \eqref{eq:stein-variance} and
\eqref{eq:stein-correction-sum} into \eqref{eq:stein-dyadic}.
Taking the supremum over $h$ gives
\begin{align}
 \W_1(S_I,\sigma\sqrt N\,Z)
 &\lesssim N^{1/2-\beta}
        +N v^{1-s}\sum_j b_j^{\beta}a_{j,s}
 \lesssim N^{1/2-\beta}, \label{eq:fractional-wasserstein}
\end{align}
since $Nv^{1-s}\asymp N^{(3-s)/2}=N^{1/2-\beta}$ and
\eqref{eq:stein-counting} bounds the series. This is \eqref{eq:main-w}.
By \eqref{eq:var} at exponent $\beta$,
$|s_n-\sigma\sqrt n|\le|s_n^2-n\sigma^2|/(\sigma\sqrt n)
\lesssim n^{1/2-\beta}$. Coupling the two Gaussians with the same $Z$
gives
\[
 \W_1(S_n,s_nZ)\le \W_1(S_n,\sigma\sqrt n\,Z)
           +|s_n-\sigma\sqrt n|\,\E|Z|\lesssim n^{1/2-\beta} .
\]
\end{proof}

\section{Concentration on an interval of random width}

Fix $2<s\le3$ with $\Theta_{1/2,s}<\infty$ and $\sigma^2>0$.
For a consecutive interval $I$ of length $N$, put
\begin{align}
 U_I=\E[S_I\mid\mathcal F_I],\qquad R_I=S_I-U_I .
 \label{eq:block}
\end{align}
By \eqref{eq:boundary} with $\ad=1/2$, $\|R_I\|_s\lesssim1$. Thus
$|\|S_I\|_2-\|U_I\|_2|\lesssim1$, and \eqref{eq:var} gives
$\Var U_I\asymp N$ for large $N$. In Theorem~\ref{thm:wasserstein}
with $p=s$ and $\ad=1/2$ the exponent is $\zeta=s/2-1$. Coupling $U_I$
with $S_I$ on their original space and using \eqref{eq:main-w} gives
\begin{align}
 \W_1(U_I,\sigma\sqrt N\,Z)
 \le \E|R_I|+\W_1(S_I,\sigma\sqrt N\,Z)
 \lesssim N^{(3-s)/2}. \label{eq:block-w}
\end{align}

We need to bound the probability that $U_I$ lies in an interval of
random width $D$. In our application $D$ is a multiple of $|R_B|$
for a distant block $B$, and its dependence on $I$ is measured by
$\sum_{i\in I}\E|\Delta_iD|$. We resample individual innovations
rather than whole blocks. Indeed, for $q$ independent centered block
sums $\xi_b$ with $\sum_b\E\xi_b^2=1$, the concentration inequality of
Chen and
Shao~\cite[Theorem~2.1, (2.2)--(2.3)]{chen:shao:2007:concentration}
has an error term $4\delta$, where $\delta$ must satisfy
\[
 \tfrac12\le\delta\sum_b\E|\xi_b|\le\delta\sqrt q,\qquad
 \text{so that}\qquad 4\delta\ge2/\sqrt q .
\]
For a fixed number of blocks this term stays bounded away from zero.

\begin{lem}[Concentration in one block]\label{lem:concentration}
Let $t$ be measurable with respect to $\mathcal F_{\Z\setminus I}$.
Let $D\ge0$ be a square-integrable function of all the innovations. Then
\begin{align}
 \P\big(|U_I-t|\le D\big)
 \lesssim \frac{1+\|D\|_2}{\sqrt N}
          +\frac1N\sum_{i\in I}\E|\Delta_iD| .
 \label{eq:concentration}
\end{align}
If $A$ depends only on the innovations outside $I$, then
\begin{align}
 \P\big(A,\ |U_I-t|\le D\big)
 \lesssim \P(A)^{1/2}
 \bigg(\frac{1+\|D\|_2}{\sqrt N}
       +\frac1N\sum_{i\in I}\|\Delta_iD\|_2\bigg).
 \label{eq:localized}
\end{align}
The constants are uniform in $I,t,D,A$. Independent auxiliary
randomness can be included among the variables outside $I$.
\end{lem}

\begin{proof}
Take $N$ large, let $E=\{|U_I-t|\le D\}$, and fix an event $A$ as in
\eqref{eq:localized}. We test $E$ by a truncated linear function. The
resulting estimate involves a sum of signed increments and a sum of
truncated squares, controlled in \eqref{eq:signed} and \eqref{eq:squared}.

\smallskip
\noindent\textit{Testing the interval.}
For $K>0$ and $d\ge0$, let $f_{d,t}$ be $u-t$ truncated at
$\pm(d+2K)$, that is,
\[
 f_{d,t}(u)=\max\{-d-2K,\min(u-t,d+2K)\}.
\]
On $E\cap\{|\Delta_i U_I|\le2K\}$ both $U_I$ and $U_I^{(i)}$ lie
in its linear part at $d=D$, since
\begin{align}
 |U_I^{(i)}-t|&\le |U_I-t|+|\Delta_iU_I|\le D+2K,\nonumber\\
 f_{D,t}(U_I)-f_{D,t}(U_I^{(i)})&=\Delta_iU_I . \label{eq:clip-linear}
\end{align}
To retain the small increments, define for $u\ge0$
\begin{align*}
 \psi(u)=
 \begin{cases}
 u,&0\le u\le K,\\
 2K-u,&K<u\le2K,\\
 0,&u>2K .
 \end{cases}
\end{align*}
Extend $\psi$ by oddness. Holding the width fixed, then resampling it,
gives for $i\in I$
\begin{align}
 &\ind_{\{|U_I-t|\le D\}}(\Delta_iU_I)\psi(\Delta_iU_I)\nonumber\\
 &\qquad\le \psi(\Delta_iU_I)
       \big(f_{D,t}(U_I)-f_{D,t}(U_I^{(i)})\big) \label{eq:clip-fixed}\\
 &\qquad\le \psi(\Delta_iU_I)
       \big(f_{D,t}(U_I)-f_{D^{(i)},t}(U_I^{(i)})\big)
       +K|\Delta_iD| . \label{eq:clip-resampled}
\end{align}
On the interval, \eqref{eq:clip-linear} gives equality in
\eqref{eq:clip-fixed} whenever $\psi(\Delta_iU_I)\ne0$.
Off the interval the right side is nonnegative, since the two factors
have the same sign. The last line uses
$|f_{d,t}(u)-f_{e,t}(u)|\le |d-e|$ and $|\psi|\le K$.

Write $\E'_i$ for integration over the independent copy $\varepsilon_i'$
with all original innovations held fixed. Define
\begin{align}
 H_i=\E'_i\big[\psi(\Delta_iU_I)\big],\qquad
 A_i=\E'_i\big[(\Delta_iU_I)\psi(\Delta_iU_I)\big].
 \label{eq:resampling-averages}
\end{align}
Put $H=\sum_{i\in I}H_i$, $Q=\sum_{i\in I}A_i$, and $V=f_{D,t}(U_I)$.
Both $H$ and $Q$ depend only on the innovations in $I$, and $Q\ge0$.
In the last line of \eqref{eq:clip-resampled}, exchange $\varepsilon_i$
and $\varepsilon_i'$. This keeps $A$ and $t$ fixed, interchanges
$V$ and $V^{(i)}=f_{D^{(i)},t}(U_I^{(i)})$, and reverses the sign of
$\psi(\Delta_i U_I)$. Hence
\begin{align}
 \E\big[\ind_A\psi(\Delta_iU_I)(V-V^{(i)})\big]
  =2\E[\ind_A V\psi(\Delta_iU_I)]=2\E[\ind_A V H_i].
 \label{eq:clip-exchange}
\end{align}
Multiply \eqref{eq:clip-resampled} by $\ind_A$, integrate out the copy
and sum over $i$. This gives
\begin{align}
 \E[\ind_A\ind_E Q]\le 2\E[\ind_A VH]
          +K\sum_{i\in I}\E[\ind_A|\Delta_iD|]. \label{eq:weighted-indicator}
\end{align}
Since $H$ is independent of $A$ and $|V|\le D+2K$,
\begin{align}
 |\E[\ind_A VH]|\le\|V\|_2\|\ind_A H\|_2
 \le(\|D\|_2+2K)\P(A)^{1/2}\|H\|_2 . \label{eq:interval-cauchy}
\end{align}
On $\{Q\ge cN\}$, $\ind_E\le\ind_E Q/(cN)$. The complementary event
$\{Q<cN\}$ is independent of $A$. Thus for every $c>0$,
\begin{align}
 \P(A\cap E)
 &\le \frac{\E[\ind_A\ind_E Q]}{cN}+\P(A)\P(Q<cN)\nonumber\\
 &\le \frac{2(\|D\|_2+2K)\P(A)^{1/2}\|H\|_2}{cN}
      +\P(A)\P(Q<cN)+\frac{K}{cN}\sum_{i\in I}\E[\ind_A|\Delta_iD|] .
 \label{eq:interval-resampling}
\end{align}

\smallskip
\noindent\textit{Bounding $\|\sum_{i\in I}H_i\|_2$.}
Write $\E_i$ for integration over the original $\varepsilon_i$ with the
other coordinates fixed. By \eqref{eq:resampling-averages},
$\E_iH_i=\E_i\E'_i\psi(U_I-U_I^{(i)})=0$, since exchanging the two
innovations reverses the sign of $\psi(U_I-U_I^{(i)})$. For distinct $i,j$, the operators $\E_i,\E_j$ commute.
Since $\E_j H_j=0$ and $\E_i(H_i-\E_jH_i)=0$, successive conditioning gives
\begin{align}
 \E[H_iH_j]
 &=\E[(H_i-\E_jH_i)H_j]
 =\E[(H_i-\E_jH_i)(H_j-\E_iH_j)] .
 \label{eq:resampling-projections}
\end{align}
To bound the two factors in \eqref{eq:resampling-projections}, resample
$\varepsilon_j$ in $H_i$ and $\varepsilon_i$ in $H_j$.
Conditional Jensen, $\Lip(\psi)=1$ and Cauchy--Schwarz give
\begin{align}
 \|H_i-\E_jH_i\|_2&\le\|\Delta_jH_i\|_2\le\|\Delta_j\Delta_iU_I\|_2,\nonumber\\
 |\E[H_iH_j]|&\le\|H_i-\E_jH_i\|_2\,\|H_j-\E_iH_j\|_2
               \le\|\Delta_j\Delta_iU_I\|_2^2 .
 \label{eq:resampling-covariance}
\end{align}
For $i\ne j$, projection onto $\mathcal F_I$ commutes with both
replacements. The triangle inequality gives
$\|\Delta_j\Delta_iX_k\|_2\le2\min(\|\Delta_iX_k\|_2,\|\Delta_jX_k\|_2)$.
By \eqref{eq:one-replacement},
\begin{align}
 \|\Delta_j\Delta_iU_I\|_2
 &\lesssim\sum_{k\in I}\min\big(\theta_{|k-i|,2},\theta_{|k-j|,2}\big)
 \lesssim\sum_{r\ge |i-j|/2}\theta_{r,2}. \label{eq:mixed}
\end{align}
For the last inequality, take the coefficient at the larger of the two
lags. That lag is at least $|i-j|/2$ and has at most four preimages $k$.
Counting the integers $1\le d\le2\min(r,u)$ gives
\begin{align}
 \sum_{d\ge1}\Big(\sum_{r\ge d/2}\theta_{r,2}\Big)^2
 &=2\sum_{r,u\ge1}\min(r,u)\theta_{r,2}\theta_{u,2}
 \le2\Big(\sum_{r\ge1}\sqrt r\,\theta_{r,2}\Big)^2. \label{eq:squared-tails}
\end{align}
There are at most $2N$ ordered pairs at each positive distance. By
$|H_i|\le K$ and \eqref{eq:resampling-covariance}--\eqref{eq:squared-tails},
\begin{align}
 \E\Big|\sum_{i\in I}H_i\Big|^2
 \le NK^2+CN\sum_{d\ge1}\Big(\sum_{r\ge d/2}\theta_{r,2}\Big)^2
 \lesssim_K N . \label{eq:signed}
\end{align}

\smallskip
\noindent\textit{Bounding $\P(\sum_{i\in I}A_i<cN)$.}
We first choose $K$ so that
\begin{align}\label{eq:lower:bound}
\sum_{i\in I}\E A_i\ge4cN.
\end{align}
Expose the innovations in $I$ in increasing order and use orthogonality
of the martingale differences. Conditional Jensen gives
\begin{align}
 \Var U_I
 &=\sum_{i\in I}\big\|\E[U_I-\E_iU_I\mid
                 \mathcal F_{I\cap(-\infty,i]}]\big\|_2^2\nonumber\\
 &\le\sum_{i\in I}\|U_I-\E_iU_I\|_2^2
 =\tfrac12\sum_{i\in I}\E(\Delta_iU_I)^2 .
 \label{eq:resampling-variance}
\end{align}
In the last equality $U_I$ and $U_I^{(i)}$ are independent copies
conditional on the innovations other than $\varepsilon_i$.
By \eqref{eq:one-replacement},
\begin{align}
 \|\Delta_iU_I\|_s
 \le \sum_{k\in I}\|\Delta_i X_k\|_s
 \le 2\sum_{k\in I}\theta_{|k-i|,s}\lesssim1 .
 \label{eq:resampling-third-moment}
\end{align}
Since $u\psi(u)\ge u^2\ind_{\{|u|\le K\}}$, the part lost to
truncation satisfies
\[
 \sum_i\E\big[(\Delta_iU_I)^2\ind_{\{|\Delta_iU_I|>K\}}\big]
 \le K^{2-s}\sum_i\E|\Delta_iU_I|^s\lesssim NK^{2-s}.
\]
It follows from \eqref{eq:resampling-variance} that
$\sum_i\E A_i\ge2\Var U_I-CNK^{2-s}$. Since $\Var U_I\asymp N$ and
$s>2$, fix $K$ large enough and then $c>0$ so that \eqref{eq:lower:bound} holds.

To control fluctuations of the weight, let $1\le r\le h$ and
$J_i=I\cap[i-r,i+r]$. Define $\widetilde A_i$ as in
\eqref{eq:resampling-averages}, with $\Delta_iU_I$ replaced by
$\Delta_i\E[S_{J_i,h}\mid\mathcal F_I]$. For the omitted $k$ use
\eqref{eq:one-replacement}. On $J_i$ conditional contraction gives
\[
 \|\Delta_i\E[S_{J_i}-S_{J_i,h}\mid\mathcal F_I]\|_s
 \le2\|S_{J_i}-S_{J_i,h}\|_s .
\]
The function $u\mapsto u\psi(u)$ is Lipschitz for fixed $K$.
It follows from \eqref{eq:interval} and \eqref{eq:envelope} that
\begin{align}
 \|A_i-\widetilde A_i\|_s
 &\lesssim \sum_{v>r}\theta_{v,s}
       +\sqrt{2r+1}\sum_{v\ge h}\theta_{v,s}
 \lesssim r^{-1/2}+\sqrt{r/h}. \label{eq:approx-squared}
\end{align}
Taking $h\asymp r^2$ makes the two terms in \eqref{eq:approx-squared}
of the same order. Take $r=\lceil N^{1/s}\rceil$ and $h=\lceil N^{2/s}\rceil$,
so that $r^{-s/2}\lesssim N^{-1/2}$. Put $\widetilde Q=\sum_i\widetilde A_i$.
Then
\begin{align}
 \|Q-\widetilde Q\|_s\le\sum_i\|A_i-\widetilde A_i\|_s
       \lesssim N r^{-1/2}\lesssim N^{1-1/(2s)}. \label{eq:approx-total}
\end{align}
In particular $\E\widetilde Q\ge3cN$ for large $N$. The variables
$\widetilde A_i$ lie in $[0,K^2]$ and depend only on innovations within
$r+h$ of $i$. Their windows are disjoint in each residue class $C$
modulo $2(r+h)+1$. For $m=s/(s-2)$, apply \eqref{eq:mart} to the
centered variables in each such class. This yields
\begin{align}
 \|\widetilde Q-\E\widetilde Q\|_m
 \lesssim_m\sum_C\sqrt{|C|}
 \le\sqrt{N\big(2(r+h)+1\big)}\lesssim\sqrt{Nh}. \label{eq:local-variance}
\end{align}
Only the bounded $\widetilde A_i$ enter this $m$th moment.
If $Q<cN$, then $|Q-\widetilde Q|>cN$ or
$|\widetilde Q-\E\widetilde Q|>cN$. By Markov's inequality,
\begin{align}
 \P(Q<cN)
 &\le (cN)^{-s}\|Q-\widetilde Q\|_s^s
       +(cN)^{-m}\|\widetilde Q-\E\widetilde Q\|_m^m\nonumber\\
 &\lesssim N^{-1/2}+N^{-(1-2/s)m/2}\lesssim N^{-1/2},
 \label{eq:squared}
\end{align}
because $(1-2/s)m=1$. At $s=3$ both moment orders are three.

Finally insert \eqref{eq:signed} and \eqref{eq:squared} in
\eqref{eq:interval-resampling}. Taking $A=\Omega$ gives
\eqref{eq:concentration} with the term $N^{-1}\sum_i\E|\Delta_iD|$.
For $A$ as in \eqref{eq:localized}, use $\P(A)\le\P(A)^{1/2}$ and
\begin{align*}
 \E[\ind_A|\Delta_iD|]\le\P(A)^{1/2}\|\Delta_iD\|_2 .
\end{align*}
This gives \eqref{eq:localized} and completes the proof.
\end{proof}

\section{The uniform Berry--Esseen bound}

Partition $\{1,\ldots,n\}$ into $q$ intervals. For random variables
$V_B$ on the same space as the projected sums $U_B$, a crossing of
$y$ by the two sums implies
\[
 \Big|\sum_B U_B-y\Big|\le\sum_B|V_B-U_B|\le q\max_B|V_B-U_B|.
\]
Taking the union over the blocks gives
\begin{align}
 \big|\P\big(\textstyle\sum_B V_B\le y\big)
       -\P\big(\textstyle\sum_B U_B\le y\big)\big|
 \le \sum_B\P\Big(\Big|\sum_J U_J-y\Big|\le q|V_B-U_B|\Big).
 \label{eq:crossing}
\end{align}
Inequality \eqref{eq:crossing} uses the random-interval comparison of
Chen and Shao~\cite[proof of Theorem~2.1, (5.1)]{chen:shao:2007:concentration}.
It permits dependence among the $V_B$.

\begin{proof}[Proof of Theorem~\ref{thm:uniform}]
Put $s=p\wedge3$, so that $2<s\le3$ and
$\Theta_{1/2,s}\le\Theta_{1/2,p}<\infty$.
Partition the sample into four consecutive intervals of lengths
differing by at most one. Pair the first with the third and the
second with the fourth. For each block $B$, its partner $I$ is at
distance at least $cn$ for large $n$. Resampling any $i\in I$ leaves
$U_B$ fixed, so \eqref{eq:one-replacement} and \eqref{eq:envelope} give
\begin{align}
 \|\Delta_iR_B\|_2
 \le\sum_{k\in B}\|\Delta_iX_k\|_2
 \lesssim \sum_{r\ge cn}\theta_{r,2}
 \lesssim n^{-1/2}.
 \label{eq:distant}
\end{align}
In \eqref{eq:crossing} take $V_B=S_B$. Apply \eqref{eq:concentration}
in $I$ at $t=y-\sum_{J\ne I}U_J$ with $D=4|R_B|$.
The center is measurable outside $I$. By \eqref{eq:boundary} and
\eqref{eq:distant}, $\|D\|_2\lesssim1$ and
$\|\Delta_iD\|_2\lesssim n^{-1/2}$ for $i\in I$. Summing over the four
blocks gives
\begin{align}
 d_{\mathrm K}\Big(S_n,\sum_B U_B\Big)\lesssim n^{-1/2}.
 \label{eq:uniform-block-replacement}
\end{align}

It remains to compare the four independent variables $U_B$ with
Gaussians. Let $I_1,I_2$ be the two halves formed by grouping adjacent
blocks in pairs, and set $V_h=\sum_{B\subseteq I_h}U_B$.
Independently for each $B$, couple $U_B$ by quantiles to a Gaussian
of variance $\sigma^2|B|$ and mean zero. Let $G_h$ be the sum of the
two Gaussians in $I_h$. Then \eqref{eq:block-w} gives
\begin{align}
 \W_1(V_h,G_h)\le
 \sum_{B\subseteq I_h}\W_1(U_B,\sigma\sqrt{|B|}\,Z)
 \lesssim n^{(3-s)/2},\qquad h=1,2 . \label{eq:paired-block-w}
\end{align}
The Gaussian distribution functions have Lipschitz constants
$L_h=(2\pi\sigma^2|I_h|)^{-1/2}\lesssim n^{-1/2}$.
Since $\E V_h=\E G_h=0$, Mattner's inequality
\eqref{eq:mattner-convolution}--\eqref{eq:mattner-equal-mean} gives
\begin{align}
 d_{\mathrm K}\Big(\sum_B U_B,\sigma\sqrt n\,Z\Big)
 &\le \tfrac12\Big(\sqrt{L_2\,\W_1(V_1,G_1)}
                  +\sqrt{L_1\,\W_1(V_2,G_2)}\Big)^2\nonumber\\
 &\lesssim n^{-1/2}n^{(3-s)/2}. \label{eq:uniform-gaussian-blocks}
\end{align}
Combining the two comparisons yields
\begin{align}
 \sup_{x\in\R}|F_n(x)-\Phi(x)|
 \lesssim n^{-1/2}+n^{-1/2}n^{(3-s)/2}
 \lesssim n^{1-s/2}. \label{eq:fractional-uniform}
\end{align}
This is \eqref{eq:main-k} for large $n$, since $s=p\wedge3$. Enlarge
the constant to cover the remaining $n$. For the exact variance, \eqref{eq:gaussian-scale} adds at most
$C n^{-1/2}\sup_x|x|e^{-x^2/8}\lesssim n^{-1/2}$.
\end{proof}

\section{The nonuniform Berry--Esseen bound}\label{sec:weighted}

\begin{proof}[Proof of Theorem~\ref{thm:nonuniform}]
Fix $p>2$ and set $s=p\wedge3$, $\beta=s/2-1$ and $t=|x|$.
Since $\Theta_{1/2,s}\le\Theta_{1/2,p}$, \eqref{eq:fractional-uniform}
gives $\sup_z|F_N(z)-\Phi(z)|\lesssim N^{-\beta}$ for every block
length $N$. This proves the claim for $t\le1$. For
$t\ge L\sqrt{\log(en)}$, apply \eqref{eq:fn} at $u=\sigma t$
and compare the tails on the side of $x$. Then
\begin{align}
 |F_n(x)-\Phi(x)|
 &\le \P(|S_n|\ge\sigma\sqrt n\,|x|)+\P(|Z|\ge|x|)\nonumber\\
 &\lesssim n^{1-p/2}|x|^{-p}+\exp(-cx^2)
 \lesssim n^{-\beta}|x|^{-p}. \label{eq:nonuniform-outer}
\end{align}
Here $1-p/2\le-\beta$. We choose $L$ large enough that
$t^p e^{-ct^2}\lesssim n^{-\beta}$ throughout this range.
It remains to consider
\begin{align}
 1\le |x|\le L\sqrt{\log(en)},\qquad y=\sigma\sqrt n\,x .
 \label{eq:range}
\end{align}
Put $q=p+1/2$. In this range, for every fixed $a>0$,
\[
 n^{-\beta}t^a\le L^a n^{-\beta}(\log(en))^{a/2}\lesssim_{a,p,L}1.
\]

\smallskip
\noindent\textit{Replacement by independent blocks.}
Partition $\{1,\ldots,n\}$ into five consecutive blocks of lengths
differing by at most one. For each $B$, form $S'_B$ using the original
innovations in $B$ and fresh innovations outside it. Use a separate
independent sequence for each $B$. The pairs $(S'_B,U_B)$ are independent
over $B$ and each has the law of $(S_B,U_B)$. We first show that
\begin{align}
 \big|\P(S_n\le y)-\P\big(\textstyle\sum_B S'_B\le y\big)\big|
 \lesssim n^{-1/2}|x|^{-q}.
 \label{eq:replacement}
\end{align}
Apply \eqref{eq:crossing} twice, with $V_B=S_B$ and $V_B=S'_B$.
For either width $D=5|V_B-U_B|$, \eqref{eq:boundary} gives
$\|D\|_p\lesssim1$. Thus $\P(D>|y|/2)\lesssim n^{-p/2}t^{-p}$.
For smaller widths, put $A_J=\{|U_J|\ge |y|/10\}$. Then
\begin{align}
 \Big\{\Big|\sum_J U_J-y\Big|\le D,\ D\le |y|/2\Big\}
 \subseteq \Big\{\Big|\sum_J U_J\Big|\ge |y|/2\Big\}
 \subseteq \bigcup_J A_J .
 \label{eq:crossing-large-block}
\end{align}

Fix $B,J$. The block $B$, its neighbors and $J$ exclude at most four
of the five blocks. Choose one of the others, $I$. Both $A_J$ and the
center $y-\sum_{H\ne I}U_H$ depend only on innovations outside $I$.
For $i\in I$, \eqref{eq:distant} bounds $\|\Delta_iD\|_2$ by
$C n^{-1/2}$ for the original sum. For $S'_B$ this difference is zero.
Since $|I|\asymp n$, \eqref{eq:localized} yields
\begin{align}
 \P\Big(A_J,\ \Big|\sum_H U_H-y\Big|\le D\Big)
 \lesssim n^{-1/2}\P(A_J)^{1/2}.
 \label{eq:large-block}
\end{align}

To bound $\P(A_J)$, use $U_J=S_J-R_J$, the Fuk--Nagaev estimate
\eqref{eq:fn} for $S_J$ and the $L^p$ bound \eqref{eq:boundary} for $R_J$.
As $|J|\asymp n$ and $|y|=\sigma\sqrt n\,t$,
\begin{align*}
 \P(A_J)
 &\le \P(|S_J|\ge |y|/20)+\P(|R_J|\ge |y|/20)\\
 &\lesssim n^{1-p/2}t^{-p}+e^{-ct^2}+n^{-p/2}t^{-p}.
\end{align*}
On \eqref{eq:range} we have $n^{1-p/2}t^{2q-p}\lesssim1$ and
$t^{2q}e^{-ct^2}\lesssim1$. Consequently
\begin{align}
 \P(A_J)^{1/2}\lesssim_{p,L} t^{-q}. \label{eq:large-block-weight}
\end{align}
Sum \eqref{eq:large-block} over $B,J$. The large widths contribute
$O(n^{-p/2}t^{-p})=O(n^{-1/2}t^{-q})$ by \eqref{eq:range}.
This proves \eqref{eq:replacement}.

\smallskip
\noindent\textit{Induction on the length of the sum.}
For $t\ge1$ we prove by induction on $n$ that
\begin{align}
 n^\beta t^p|F_n(x)-\Phi(x)|\le A+M t^{-1/2}.
 \label{eq:induction-error}
\end{align}
Choose $n_0$ so that $n/6\le |B|\le n/4$ whenever $n\ge n_0$.
Choose $A$ to cover the outer range by \eqref{eq:nonuniform-outer}
and the finitely many $n<n_0$ by Markov's inequality at order $p$.
It remains to consider $n\ge n_0$ in \eqref{eq:range}.

Order the five blocks as $B_1,\ldots,B_5$. Let $G_i$ be independent
centered Gaussians with variances $\sigma^2|B_i|$, independent of the
block sums. At the $i$th replacement set
\[
 H_i=\sum_{j<i}G_j+\sum_{j>i}S'_{B_j},\qquad
 N_i=|B_i|,\qquad z_i=\frac{y-H_i}{\sigma\sqrt{N_i}}.
\]
By stationarity $S'_{B_i}$ has the law of $S_{N_i}$, and both
$S'_{B_i}$ and $G_i$ are independent of $H_i$. Conditioning on $H_i$
and telescoping over the five replacements give
\begin{align}
 &\P\Big(\sum_B S'_B\le y\Big)-\Phi(x)\nonumber\\
 &\quad=\sum_{i=1}^5\big(\P(S'_{B_i}+H_i\le y)-\P(G_i+H_i\le y)\big)
       =\sum_{i=1}^5\E\big[F_{N_i}(z_i)-\Phi(z_i)\big].
 \label{eq:block-conditional}
\end{align}
Fix one summand and write $B=B_i$, $N=N_i$, $H=H_i$ and $z=z_i$.

Following Senatov~\cite[(6)--(9)]{senatov:1982:nonuniform}, split the
expectation according to the shift $H$. Choose $0<\eta<1/2$ with
$\rho=4^{-1/4}(1-\eta)^{-7/2}<1$, and put $\delta=\eta t^{-1/2}$.
On $|H|\le\delta|y|$, write $r_B=N/n$. Then
\[
 |z|\ge (1-\delta)t/\sqrt{r_B},\qquad
 w:=t/|z|\le \sqrt{r_B}/(1-\delta)\le1 .
\]
Here $|z|\ge1$, so induction applies at $(N,z)$. Since $w\le1$ and
$p\ge s$, the two powers that occur in the induction bound satisfy
\[
 r_B^{-\beta}w^p\le \frac{r_B}{(1-\delta)^s},\qquad
 r_B^{-\beta}w^{p+1/2}\le \frac{r_B^{5/4}}{(1-\delta)^{s+1/2}} .
\]
The exponents of $r_B$ are $s/2-\beta=1$ and
$(s+1/2)/2-\beta=5/4$. Thus \eqref{eq:induction-error} at length $N$
gives
\begin{align}
 n^\beta t^p|F_N(z)-\Phi(z)|
 &\le r_B^{-\beta}w^p\big(A+M w^{1/2}t^{-1/2}\big)\nonumber\\
 &\le A(1-\delta)^{-3}r_B
       +M(1-\eta)^{-7/2}r_B^{5/4}t^{-1/2}. \label{eq:contract}
\end{align}

If $|H|>\delta|y|=\eta\sigma\sqrt{nt}$, one of the four terms in $H$
exceeds $\delta|y|/4$ in absolute value. Apply \eqref{eq:fn} at order
$p$ to the block terms and the Gaussian tail bound to the Gaussian terms.
Since all block lengths are comparable to $n$, a union bound gives
\begin{align*}
 \P(|H|>\delta|y|)\lesssim_{p,\eta}
 n^{1-p/2}t^{-p/2}+\exp(-c_\eta t)\lesssim_{p,\eta,L} t^{-q},
\end{align*}
where $n^{1-p/2}t^{q-p/2}\lesssim_{p,L}1$ by \eqref{eq:range}. The uniform estimate at the start of the proof now gives
\begin{align}
 \E\big[\ind_{\{|H|>\delta|y|\}}\,|F_N(z)-\Phi(z)|\big]
 \le C N^{-\beta}\,\P(|H|>\delta|y|)
 \lesssim_{p,\eta,L}n^{-\beta}t^{-q}.
 \label{eq:induction-large-shift}
\end{align}

When the five upper bounds are added, the coefficients of $A$ sum to
$(1-\delta)^{-3}\le1+C_\eta t^{-1/2}$. For the term $M t^{-1/2}$,
the extra power $r_B^{1/4}$ gives
\begin{align}
 \sum_B r_B=1,\qquad
 (1-\eta)^{-7/2}\sum_B r_B^{5/4}
 \le (1-\eta)^{-7/2}(\max_B r_B)^{1/4}\sum_Br_B\le\rho<1 .
 \label{eq:induction-coefficient}
\end{align}
Sum \eqref{eq:contract} in \eqref{eq:block-conditional}. By
\eqref{eq:induction-coefficient}, the small shifts contribute at most
$A+(C_\eta A+\rho M)t^{-1/2}$ after multiplication by $n^\beta t^p$.
For the block replacement and the large shifts, \eqref{eq:replacement}
and \eqref{eq:induction-large-shift} give
\[
 n^\beta t^p\big(n^{-1/2}t^{-q}+n^{-\beta}t^{-q}\big)
  =(n^{\beta-1/2}+1)t^{-1/2}\le2t^{-1/2}.
\]
Combining these estimates gives
\[
 n^\beta t^p|F_n(x)-\Phi(x)|
 \le A+(C+C_\eta A+\rho M)t^{-1/2}.
\]
Choosing $M\ge(C+C_\eta A)/(1-\rho)$ closes the induction. Together
with the uniform estimate for $t\le1$, this proves \eqref{eq:main-nonuniform}.

Finally take $u=s_n/(\sigma\sqrt n)$. By \eqref{eq:variance-normalization},
$1/2\le u\le2$ for large $n$, so $1+|ux|^p\asymp_p1+|x|^p$.
Applying \eqref{eq:main-nonuniform} at $ux$ in \eqref{eq:gaussian-scale} gives
\begin{align*}
 \big|\P(S_n\le s_n x)-\Phi(x)\big|
 &\lesssim_p \frac{n^{-\beta}}{1+|ux|^p}
                +n^{-1/2}|x|\exp(-x^2/8)
 \lesssim_p \frac{n^{-\beta}}{1+|x|^p} .
\end{align*}
\end{proof}

\section{Proofs of the counterexamples}\label{sec:proof-counterexamples}

\subsection{The Gaussian linear lower bound}\label{sec:proof-lower-linear}

\begin{proof}[Proof of Proposition~\ref{prop:linear}]
Take independent standard normal innovations and set
\begin{align*}
 a_r=(1+r)^{-1-b}\quad(r\ge0),\qquad
 X_k=\sum_{r\ge0}a_r\varepsilon_{k-r}.
\end{align*}
At lag $r\ge1$, replacement changes exactly one term. Hence
\[
 \theta_{r,p}=a_r\|\varepsilon_0-\varepsilon'_0\|_p,\qquad
 \sum_{r\ge1}r^\ad\theta_{r,p}\asymp_p \sum_{r\ge1}r^{\ad-1-b}<\infty .
\]
The last inequality uses $\ad<b$. Positivity and monotonicity of $a_r$
also give, for $h\ge0$,
\begin{align}
 a_0a_h\le\E X_0X_h=\sum_{r\ge0}a_ra_{r+h}
 \le a_h\sum_{r\ge0}a_r,\qquad
 \sigma^2=\Big(\sum_{r\ge0}a_r\Big)^2.
 \label{eq:linear-covariance}
\end{align}
Substituting \eqref{eq:linear-covariance} in the variance identity
\eqref{eq:variance-identity} from the proof of Lemma~\ref{lem:variance} gives
\begin{align}
 n\sigma^2-s_n^2
 =2\sum_{h\ge1}(n\wedge h)\E X_0X_h
 \asymp\sum_{h\le n}h^{-b}+n\sum_{h>n}h^{-1-b}
 \asymp n^{1-b}.
 \label{eq:linear-variance-gap}
\end{align}
Put $u_n=\sigma\sqrt n/s_n\ge1$. Dividing
\eqref{eq:linear-variance-gap} by $\sigma\sqrt n+s_n\asymp\sqrt n$
gives $\sigma\sqrt n-s_n\asymp n^{1/2-b}$ and $u_n-1\asymp n^{-b}$.
Since $S_n$ has the law of $s_nZ$, the common-$Z$ coupling and the
Lipschitz test $x\mapsto|x|$ give
\[
 \W_1(S_n,\sigma\sqrt n\,Z)=(\sigma\sqrt n-s_n)\E|Z|\asymp n^{1/2-b}.
\]
For the Kolmogorov distance, evaluate at $x=1$ for the lower bound and
apply the mean value theorem for the upper bound. Since $u_n\ge1$,
\[
 \Phi(u_n)-\Phi(1)
 \le \sup_x|\Phi(u_nx)-\Phi(x)|
 \le (u_n-1)\sup_x |x|\phi(x).
\]
Both ends are of order $n^{-b}$.

Since $S_n$ is Gaussian, all its cumulants of order at least three
vanish. The error in this example is due to the scale alone.
\end{proof}

\subsection{Common estimates for the nonlinear constructions}
\label{sec:proof-lower-scales}

We verify the construction in \eqref{eq:hermite-process} before
choosing the nonlinear function. The estimates will be used for
$g=H_2$, $g=H_3$ and the bounded cutoff. They hold for any twice
continuously differentiable $g$ whose first two derivatives grow at
most polynomially, with either $c_L=L^{1/2-b}$ or $c_L=\log L$.
Write
\begin{align*}
 B_{k,L}=g(Z_{k,L})-g(Z_{k-1,L}).
\end{align*}
The denominator in \eqref{eq:moving-average} is asymptotic to $\sqrt L$.
The endpoint values and Lipschitz bound of $w$ give
\begin{align}
 \max_r|a_{r,L}|\lesssim L^{-1/2},\qquad
 \max_r|a_{r,L}-a_{r-1,L}|\lesssim L^{-3/2},\qquad
 \sum_r|a_{r,L}-a_{r-1,L}|^2\lesssim L^{-2}. \label{eq:taper}
\end{align}
The last sum is $\Var(Z_{k,L}-Z_{k-1,L})$. Thus for every finite $q\ge1$
the difference has $L^q$ norm $O_q(L^{-1})$, and the mean value formula
and H\"older's inequality give $\|B_{k,L}\|_q\lesssim_{g,q}L^{-1}$.
For either choice of $c_L$ the series $\sum_L c_L/L$ converges.
It follows that \eqref{eq:hermite-process} converges absolutely almost
surely and in $L^q$, and defines a centered stationary causal process.

To check \eqref{eq:dependence}, replace $\varepsilon_{k-r}$ by an
independent copy. The arguments $u=Z_{k,L}$ and $v=Z_{k-1,L}$ change
by $s=a_{r,L}d$ and $t=a_{r-1,L}d$, where
$d=\varepsilon'_{k-r}-\varepsilon_{k-r}$. First shift both arguments
by $t$, then the first by $s-t$. Subtracting the original increment
from the resampled one gives
\begin{align}
 -\Delta_{k-r}B_{k,L}
 &=g(u+s)-g(v+t)-g(u)+g(v)\nonumber\\
 &=\int_t^s g'(u+y)\,\dd y
  +\int_0^t\big(g'(u+y)-g'(v+y)\big)\,\dd y .
 \label{eq:coboundary-change}
\end{align}
The $L^q$ norm of the first integral is
$O_{g,q}(|a_{r,L}-a_{r-1,L}|)$. In the second, the mean value formula
for $g'$ supplies a factor $|u-v|$. The Gaussian arguments and $d$
have bounded moments of each fixed order. Thus \eqref{eq:taper}
and H\"older's inequality give
\begin{align}
 \|\Delta_{k-r}B_{k,L}\|_q
 \lesssim_{g,q}|a_{r,L}-a_{r-1,L}|+|a_{r-1,L}|L^{-1}
 \lesssim_{g,q} L^{-3/2}. \label{eq:coboundary-unconditional}
\end{align}
The change vanishes for $r>L$. Both increment bounds are uniform over
translates of a function with bounded first and second derivatives.

At each scale the sum over $k$ telescopes as in \eqref{eq:perturbed-walk}.
The $L^q$ norm of the endpoint difference is at most $C_{g,q}\min(1,n/L)$.
Summing \eqref{eq:coboundary-unconditional} over scales and splitting the
endpoint sum at $n$ gives
\[
 \theta_{r,q}\lesssim\sum_{L\ge r}c_L L^{-3/2},\qquad
 \|R_n\|_q\lesssim \frac{1}{\sqrt n}
       \bigg(\sum_{L\le n}c_L+n\sum_{L>n}\frac{c_L}{L}\bigg).
\]
For $r\ge1$ and $n\ge2$ these dyadic sums satisfy
\begin{align}
 \theta_{r,q}&\lesssim r^{-1-b},
 &\|R_n\|_q&\lesssim n^{-b} &&(c_L=L^{1/2-b}),\nonumber\\
 \theta_{r,q}&\lesssim r^{-3/2}\log(2r),
 &\|R_n\|_q&\lesssim n^{-1/2}(\log n)^2 &&(c_L=\log L).
 \label{eq:hermite-rates}
\end{align}
In the logarithmic case, $\sum_{L\le n}\log L\lesssim(\log n)^2$ and
$n\sum_{L>n}L^{-1}\log L\lesssim\log n$. The bound
$\sum_{L\ge r}c_L L^{-3/2}$ decreases in $r$, so the coefficient estimates
also hold uniformly at lags $\ell\ge r$. Summing with weight $r^\ad$
gives the claimed dependence conditions. The covariance series converges
absolutely by \eqref{eq:cov}. Since $\|R_n\|_2\to0$, its sum is
$\lim_n\|G_n+R_n\|_2^2=1$.

\smallskip
\noindent\textit{The first correction to the distribution function.}
The independent walk $B_n$ in \eqref{eq:two-walks} lets us expand
$F_n$ even though $R_n$ depends on $T_n$. Its variance is $\tau^2=1/2$;
denote its distribution function and density by $\Phi_\tau,\phi_\tau$.
Conditioning on $(T_n,R_n)$ and applying Taylor's formula gives
\begin{align}
 F_n(x)-\Phi(x)
 &=\E\big[\Phi_\tau(x-T_n-R_n)-\Phi_\tau(x-T_n)\big]\nonumber\\
 &=-\phi(x)\E[R_n\mid G_n=x]+e_n(x),\qquad
 \|e_n\|_\infty+\int_\R|e_n(x)|\,\dd x\lesssim\E R_n^2 .
 \label{eq:conditional-cdf}
\end{align}
Indeed, the linear term is $-\E[R_n\phi_\tau(x-T_n)]$. For every bounded
measurable $h$, conditioning on $(T_n,R_n)$ gives
\begin{align*}
 \E[h(G_n)R_n]=\int_\R h(x)\E[R_n\phi_\tau(x-T_n)]\,\dd x .
\end{align*}
Dividing $\E[R_n\phi_\tau(x-T_n)]$ by $\phi(x)$ therefore gives a
continuous version of the conditional mean. The remainder is
\begin{align*}
 e_n(x)=\E\bigg[R_n^2\int_0^1(1-t)\phi_\tau'(x-T_n-tR_n)\,\dd t\bigg].
\end{align*}
Translation preserves the supremum and integral norms. Consequently
\[
 \|e_n\|_\infty+\|e_n\|_1
 \le\tfrac12\big(\|\phi_\tau'\|_\infty+\|\phi_\tau'\|_1\big)\E R_n^2 ,
\]
where the norms of the functions are taken with respect to Lebesgue measure.

The left endpoint $Z_{0,L}$ is independent of $G_n$. At the right
endpoint the correlation with $G_n$ is
\begin{align}
 \rho_{n,L}=\frac1{\sqrt{2n}}\sum_{r=0}^{(n\wedge L)-1}a_{r,L}
 \lesssim\min\big(\sqrt{L/n},\sqrt{n/L}\big).
 \label{eq:window-correlation}
\end{align}
All the coefficients are nonnegative, and $\rho_{n,L}=\Cov(Z_{n,L},T_n)\le1/\sqrt2$.
For the dyadic $L_n\in(n/2,n]$,
the sum includes them all, and $\sum_r a_{r,L_n}\asymp\sqrt{L_n}$ since
$\int_0^1w(u)\,\dd u>0$. Thus $\rho_{n,L_n}$ is bounded below for large $n$.

For comparison, fixed coefficients with $\sum_{r\ge0}a_r^2=1$
and $\sum_{r\ge0}|a_r|<\infty$ give
\begin{align*}
 \big|\operatorname{Corr}\big(\sum_{r\ge0}a_r\varepsilon_{n-r},G_n\big)\big|
 \le\frac1{\sqrt{2n}}\sum_{r\ge0}|a_r|.
\end{align*}
A fixed summable filter therefore has correlation $O(n^{-1/2})$ with
the walk. At $L=L_n$, the correlation stays bounded away from zero.

For the Hermite and cutoff examples, the
conditional law of $Z_{n,L}$ given $G_n=x$ is
$\mathcal N(\rho x,1-\rho^2)$ with $\rho=\rho_{n,L}$. Taking second
and third moments gives
\[
 \E[H_2(Z_{n,L})\mid G_n=x]=\rho^2 H_2(x),\qquad
 \E[H_3(Z_{n,L})\mid G_n=x]=\rho^3 H_3(x).
\]
Here $\sigma=1$, so $F_n$ is the distribution function of $S_n/\sqrt n$.
A lower bound on a fixed interval gives both distances.
For any $v>0$ put $\lambda=v/\sqrt n$ and
$D_\lambda(x)=F_n(x)-\Phi(x/\lambda)$. By \eqref{eq:wasserstein-duality},
for every $a<b$,
\[
 \min\bigg\{d_{\mathrm K}(S_n,vZ),
             \frac{\W_1(S_n,vZ)}{\sqrt n\,(b-a)}\bigg\}
 \ge \inf_{a\le x\le b}|D_\lambda(x)| .
\]
Indeed the two distances are $\|D_\lambda\|_\infty$ and
$\sqrt n\int_\R|D_\lambda(x)|\,\dd x$.

\subsection{The third-cumulant obstruction}\label{sec:proof-third-cumulant}

\begin{proof}[Proof of Proposition~\ref{prop:third-cumulant}]
In \eqref{eq:hermite-process} take $g=H_2$ and $c_L=L^{1/2-b}$.
The common estimates above give the required dependence condition,
$\sigma^2=1$ and $\|R_n\|_q\lesssim_q n^{-b}$ for every finite $q$.
Use the conditional $H_2$ identity above at the final endpoint.
At the initial endpoint, independence gives $\E[H_2(Z_{0,L})\mid G_n]=0$.
Thus
\begin{align}
 \E[R_n\mid G_n=x]=A_{2,n}H_2(x),\qquad
 A_{2,n}=\frac1{\sqrt n}\sum_L L^{1/2-b}\rho_{n,L}^2\asymp n^{-b}.
 \label{eq:third-coefficient}
\end{align}
For the lower bound keep $L=L_n\in(n/2,n]$. For the upper bound,
\eqref{eq:window-correlation} gives
\begin{align*}
 A_{2,n}
 &\lesssim n^{-3/2}\sum_{L\le n}L^{3/2-b}
       +\sqrt n\sum_{L>n}L^{-1/2-b}
 \lesssim n^{-b}.
\end{align*}
These bounds also give local uniform convergence of the conditional
means for finite sums over $L$. Convergence in $L^1$ of the endpoint
series identifies their limit with the conditional mean in
\eqref{eq:third-coefficient}.

The Gaussian identities $\E[ZH_2(Z)]=0$ and
$\E[Z^2H_2(Z)]=2$ now give
\begin{align*}
 \E[G_nR_n]=0,\qquad \E[G_n^2R_n]=2A_{2,n},\qquad
 s_n^2/n=1+\E R_n^2=1+O(n^{-2b}).
\end{align*}
Changing the signs of all innovations reverses $G_n$ and leaves $R_n$
fixed. Hence $\E[G_nR_n^2]=0$. Expanding the third moment and then
dividing by $(s_n/\sqrt n)^3$ yields
\begin{align*}
 \kappa_3(G_n+R_n)&=3\E[G_n^2R_n]+\E R_n^3
                  =6A_{2,n}+O(n^{-3b}),\\
 \kappa_3(S_n/s_n)&=6A_{2,n}+O(n^{-3b}).
\end{align*}

Substitute \eqref{eq:third-coefficient} in
\eqref{eq:conditional-cdf}. Uniformly in $x$,
\begin{align}
 F_n(x)-\Phi(x)=-A_{2,n}(x^2-1)\phi(x)+O(n^{-2b}).
 \label{eq:third-cdf}
\end{align}
At zero, $D_\lambda(0)=F_n(0)-1/2\gtrsim n^{-b}$ for every $\lambda>0$.
In fact \eqref{eq:third-cdf} gives $F_n-\Phi\ge c n^{-b}$ throughout
$[-1/2,1/2]$ for large $n$. On one half of this interval a change in
Gaussian scale can only increase the gap. More precisely,
\[
 D_\lambda(x)\ge F_n(x)-\Phi(x)\qquad
 \begin{cases}
 0\le x\le1/2,&\lambda\ge1,\\
 -1/2\le x\le0,&\lambda\le1.
 \end{cases}
\]
The interval bound of Section~\ref{sec:proof-lower-scales} gives
$\W_1(S_n,vZ)\gtrsim n^{1/2-b}$. For the upper bounds at $v=\sqrt n$,
take the supremum and the integral in \eqref{eq:conditional-cdf},
using boundedness and integrability of $H_2\phi$. Changing the normalized
Gaussian scale to $s_n/\sqrt n=1+O(n^{-2b})$ adds $O(n^{-2b})$ in
either distance by the Gaussian comparison in Section~\ref{sec:proof-lower-linear}.
The scalar-innovation version is established in
Section~\ref{sec:proof-scalar-innovations}.
\end{proof}

\subsection{The bounded cutoff}\label{sec:proof-cutoff}
To prove the bounds in Section~\ref{sec:counter-cutoff}, take
$c_L=L^{1/2-b}$ in \eqref{eq:hermite-process} and let $g$ be a smooth
nondecreasing cutoff, zero
on $(-\infty,1]$ and one on $[2,\infty)$. Conditioning the right endpoint
in \eqref{eq:perturbed-walk} and using the independence of the left endpoint gives
\begin{align*}
 \E[R_n\mid G_n=x]=\frac1{\sqrt n}\sum_L L^{1/2-b}
 \big(\E g(\rho_{n,L}x+\sqrt{1-\rho_{n,L}^2}\,Z)-\E g(Z)\big).
\end{align*}
The series converges locally uniformly in $x$. Indeed, the difference
of expectations is $O(\rho_{n,L}|x|+\rho_{n,L}^2)$, and splitting
the dyadic sum at $n$ in \eqref{eq:window-correlation} gives
$\sum_L L^{1/2-b}\rho_{n,L}\lesssim n^{1/2-b}$.
At $x=0$ put $u=(1-\rho_{n,L}^2)^{1/2}$. Since $g'$ is nonnegative
and supported in $[1,2]$,
\[
 \E g(Z)-\E g(uZ)
 =\int_1^2 g'(v)\big(\Phi(v/u)-\Phi(v)\big)\,\dd v\ge0 .
\]

For $L=L_n$ this difference is bounded below by a positive constant,
since $\rho_{n,L_n}$ is bounded away from zero and $\int_1^2g'(y)\,\dd y=1$.
Thus $\E[R_n\mid G_n=0]\le-c n^{-b}$. Moving from $0$ to $x$
changes the conditional mean of $g(Z_{n,L})$ by at most
$\|g'\|_\infty\rho_{n,L}|x|$, and hence that of $R_n$ by at most
$C|x|n^{-b}$. From
\eqref{eq:conditional-cdf}, for some fixed $\delta>0$ and large $n$,
\begin{align}
 F_n(x)-\Phi(x)\ge c n^{-b},\qquad |x|\le\delta .
 \label{eq:cutoff-median}
\end{align}
Apply the same interval argument to \eqref{eq:cutoff-median} with
$[0,\delta]$ for $\lambda\ge1$ and $[-\delta,0]$ for $\lambda\le1$.
It gives both lower bounds uniformly over $v>0$. For the upper bounds,
coupling with $G_n$ and conditioning on $(T_n,R_n)$ give, respectively,
\[
 \W_1(G_n+R_n,G_n)\le\E|R_n|,\qquad
 d_{\mathrm K}(G_n+R_n,G_n)\le\|\phi_\tau\|_\infty\,\E|R_n|.
\]
Both are $O(n^{-b})$, as is $|s_n/\sqrt n-1|\le\|R_n\|_2$.

\subsection{The symmetric and logarithmic examples}\label{sec:proof-symmetric}

\begin{proof}[Proof of Proposition~\ref{prop:all-scales} and Corollary~\ref{cor:all-exponents}]
Take $c_L=L^{1/2-b}$ for \eqref{eq:best-gaussian} and $c_L=\log L$
for \eqref{eq:best-gaussian-log}.
Take $g=H_3$. The conditional $H_3$ identity in
Section~\ref{sec:proof-lower-scales} and independence of the initial
window give
\begin{align}
 \E[R_n\mid G_n=x]=A_nH_3(x),\qquad
 A_n=\frac1{\sqrt n}\sum_L c_L\rho_{n,L}^3\asymp\frac{c_{L_n}}{\sqrt n}.
 \label{eq:hermite-coefficient}
\end{align}
For the lower bound keep $L=L_n$. For the upper bound write $L=2^jL_n$
in \eqref{eq:window-correlation}. Then $\rho_{n,L}^3\lesssim2^{-3|j|/2}$,
which is summable against either $2^{j(1/2-b)}$ or $1+|j|$. In particular,
$\|R_n\|_4^2=o(A_n)$ in both cases by \eqref{eq:hermite-rates}.

\smallskip
\noindent\textit{The fourth cumulant and the choice of scale.}
Changing the signs of all innovations changes the sign of every $X_k$,
so $\E S_n^3=0$. Multiplying \eqref{eq:hermite-coefficient} by $G_n$
and $G_n^3$ and taking expectations gives
$\E[G_nR_n]=0$ and $\E[G_n^3R_n]=6A_n$. Consequently
$s_n^2/n=1+\E R_n^2$. Expanding the fourth cumulant gives
\begin{align*}
 \kappa_4(G_n+R_n)
 &=4\E[G_n^3R_n]+6\E[(G_n^2-1)R_n^2]+4\E[G_nR_n^3]+\kappa_4(R_n)\\
 &=24A_n+O(\|R_n\|_4^2).
\end{align*}
The last line follows by H\"older's inequality. Division by $(s_n^2/n)^2$
gives the same expansion for $\kappa_4(S_n/s_n)$. At the exact standard
deviation, \eqref{eq:conditional-cdf} and \eqref{eq:hermite-coefficient}
therefore give, uniformly in $x$,
\begin{align}
 \P(S_n\le s_nx)-\Phi(x)
 =-\frac{\kappa_4(S_n/s_n)}{24}H_3(x)\phi(x)+O(\|R_n\|_4^2).
 \label{eq:hermite-exact-cdf}
\end{align}
Here replacing $x$ by $(s_n/\sqrt n)x$ costs
$O(\E R_n^2)$, since $x\phi(x)$ and $x(H_3\phi)'(x)$ are bounded.

At $x=1$ and $x=2$ the leading terms of $F_n-\Phi$ are $2A_n\phi(1)$
and $-2A_n\phi(2)$. These signs persist on fixed intervals. Indeed
$H_3(x)=x(x^2-3)$ and $\|e_n\|_\infty=o(A_n)$ give
\[
 \inf_{1\le x\le3/2}(F_n(x)-\Phi(x))\gtrsim A_n,\qquad
 \inf_{2\le x\le5/2}(\Phi(x)-F_n(x))\gtrsim A_n.
\]
If $\lambda\ge1$ use the first interval, where $\Phi(x/\lambda)\le\Phi(x)$.
If $\lambda\le1$ use the second, where $\Phi(x/\lambda)\ge\Phi(x)$.
The interval bound of Section~\ref{sec:proof-lower-scales} now gives
\[
 d_{\mathrm K}(S_n,vZ)\gtrsim A_n,\qquad
 \W_1(S_n,vZ)\gtrsim\sqrt n\,A_n
 \qquad(v>0).
\]

The same expansion describes the quantiles. Let $Q_n=F_n^{-1}$.
The independent Gaussian summand gives $F_n$ a positive density.
For $x$ in a compact interval $K$, write $u=Q_n(\Phi(x))$.
Since $\|F_n-\Phi\|_\infty=O(A_n)$ and $\phi$ is bounded below
on a neighborhood of $K$, $u=x+O_K(A_n)$. By \eqref{eq:conditional-cdf},
\[
 0=F_n(u)-\Phi(x)
 =\phi(x)\big(u-x-A_nH_3(x)\big)+O_K(A_n^2+\E R_n^2).
\]
This gives, uniformly on $K$,
\begin{align}
 Q_n(\Phi(x))=x+A_nH_3(x)+o_K(A_n). \label{eq:hermite-quantile}
\end{align}
For $c_L=L^{1/2-b}$ the remainder is $O_K(n^{-2b})$.
The quantiles of $S_n/s_n$ have the same expansion because
$s_n/\sqrt n=1+O(\E R_n^2)$.

For the upper bounds at $v=\sqrt n$, take the supremum or integrate
the absolute value in \eqref{eq:conditional-cdf}, using
\eqref{eq:hermite-coefficient} and \eqref{eq:wasserstein-duality}.
Both distances for $S_n/\sqrt n$ are $O(A_n)$. As in the proof of
Proposition~\ref{prop:linear}, changing the
Gaussian scale from $1$ to $s_n/\sqrt n$ costs at most
$C|s_n/\sqrt n-1|=O(\E R_n^2)$ in either distance.
Since $A_n\asymp n^{-b}$ or $A_n\asymp(\log n)/\sqrt n$, this proves
\eqref{eq:best-gaussian} and \eqref{eq:best-gaussian-log}.
\end{proof}

\subsection{Scalar Gaussian innovations}\label{sec:proof-scalar-innovations}
For each of the nonlinear examples above, the lower bounds also hold
for a process driven by the $\varepsilon_k$ alone. Set $\widetilde X_k=\sqrt2 X_k-\xi_k$ in \eqref{eq:hermite-process}
and $\widetilde S_n=\sum_{k=1}^n\widetilde X_k$. Then
$\sqrt2 S_n=\widetilde S_n+\sum_{k=1}^n\xi_k$, with independent
summands. Thus $\Var\widetilde S_n=2s_n^2-n$. At positive lags each
replacement difference is multiplied by $\sqrt2$, so the dependence
conditions and $\sigma^2=1$ carry over. Adding the same independent
Gaussian to both laws contracts
$d_{\mathrm K}$ by conditioning, and $\W_1$ by coupling. Hence, for
$w^2=(v^2+n)/2$ and $v,w>0$,
\begin{align*}
 d_{\mathrm K}(\widetilde S_n,vZ)&\ge d_{\mathrm K}(S_n,wZ),&
 \W_1(\widetilde S_n,vZ)&\ge\sqrt2\,\W_1(S_n,wZ).
\end{align*}
Additivity of cumulants for independent sums gives
\begin{align*}
 \kappa_3(\widetilde S_n)=2^{3/2}\kappa_3(S_n),\qquad
 \kappa_4(\widetilde S_n)=4\kappa_4(S_n).
\end{align*}
Thus the third-cumulant and fourth-cumulant obstructions also persist
without the additional independent Gaussian walk.

\subsection{The relative-tail obstruction}\label{sec:proof-lower-tail}

\begin{proof}[Proof of Proposition~\ref{prop:coboundary}]
\textit{Construction.}
Choose $0<b<c$ sufficiently close to $c$ that
$\ad<1/2+b^2/(2p)$. Fix an integer $m>\max\{3,p,c^2\}$,
and choose $\eta>0$ small enough that
\begin{align}
 \eta<1/2,\qquad \eta<b^2/(2m),\qquad
 \ad+\eta<\tfrac12+\frac{b^2}{2p}. \label{eq:budget}
\end{align}
Use the moving averages \eqref{eq:moving-average} from
Section~\ref{sec:counter-construction}. Here choose $w$ so that
$b/c<\rho=\int_0^1 w(u)\,\dd u<1$. A function equal to one except
for short linear tapers at the ends has this property after normalization
in $L^2[0,1]$. Take a smooth function $f$ with values in $[0,1]$,
equal to zero on $(-\infty,0]$ and to one on $[1,\infty)$. Define
\begin{align}
 t_L=b\sqrt{\log L},\qquad
 U_k=\sum_L L^\eta f(Z_{k,L}-t_L),\qquad
 X_k=\varepsilon_k+U_k-U_{k-1}. \label{eq:construction}
\end{align}
The sum defining $U_k$ in \eqref{eq:construction} runs over the chosen
dyadic scales. The Gaussian tail bound gives
\begin{align*}
 \|L^\eta f(Z_{k,L}-t_L)\|_m
 \le L^\eta\P(Z_{k,L}>t_L)^{1/m}\le L^{\eta-b^2/(2m)}.
\end{align*}
By \eqref{eq:budget}, $\eta-b^2/(2m)<0$. Thus $U_k\ge0$ exists in $L^m$, and the process
in \eqref{eq:construction} is centered, stationary and causal.

Writing $H_n=\sum_{k=1}^n\varepsilon_k$ and summing
\eqref{eq:construction} over $k$ gives
\begin{align}
 S_n=H_n+U_n-U_0,\qquad
 |s_n-\sqrt n|\le\|U_n-U_0\|_2\le2\|U_0\|_2. \label{eq:coboundary-sum}
\end{align}
We also have $\|U_n-U_0\|_3\le2\|U_0\|_3$. Expanding the cube,
using $\E H_n^3=0$ and $\|H_n\|_3=\sqrt n\,\|Z\|_3$, gives
\begin{align*}
 |\E S_n^3|
 \le 3\|H_n\|_3^2\|U_n-U_0\|_3
    +3\|H_n\|_3\|U_n-U_0\|_3^2+\|U_n-U_0\|_3^3=O(n).
\end{align*}

\smallskip
\noindent\textit{Dependence coefficients.}
For $B_{k,L}=f(Z_{k,L}-t_L)-f(Z_{k-1,L}-t_L)$, the increment estimates
from \eqref{eq:taper}--\eqref{eq:coboundary-unconditional} in
Section~\ref{sec:proof-lower-scales} give
$\|B_{k,L}\|_q\lesssim_q L^{-1}$ and
$\|\Delta_{k-r}B_{k,L}\|_q\lesssim_q L^{-3/2}$ for every finite $q\ge1$.
The constants are uniform in $t_L$ because the derivative bounds in
\eqref{eq:coboundary-change} depend only on $\|f'\|_\infty$ and
$\|f''\|_\infty$. For the moments of $X_0$ we can also keep the
dependence on $q$ explicit. The Lipschitz bound on $f$ and the Gaussian
increment in \eqref{eq:taper} give, for $q\ge2$,
\begin{align*}
 \|X_0\|_q
 &\le\|Z\|_q+\|f'\|_\infty\sum_L L^\eta\|Z_{0,L}-Z_{-1,L}\|_q\\
 &\le\big(1+C\sum_L L^{\eta-1}\big)\|Z\|_q\le C\sqrt q.
\end{align*}
Consequently, for sufficiently small $\lambda>0$,
\begin{align*}
 \E e^{\lambda X_0^2}
 =1+\sum_{j\ge1}\frac{\lambda^j\E|X_0|^{2j}}{j!}
 \le1+\sum_{j\ge1}\frac{\lambda^j(C\sqrt{2j})^{2j}}{j!}<\infty.
\end{align*}
To get the additional decay in the dependence coefficients, we now use
the probability that the cutoff changes.
On $\{\Delta_{k-r}B_{k,L}\ne0\}$ at least one of $Z_{k,L},Z_{k-1,L}$
or their replacements exceeds $t_L$, since $f$ vanishes on $(-\infty,0]$.
Each has the standard normal law, so
$\P(\Delta_{k-r}B_{k,L}\ne0)\le4(1-\Phi(t_L))\le4L^{-b^2/2}$.
For $q>p$, apply H\"older's inequality on $\{\Delta_{k-r}B_{k,L}\ne0\}$
together with \eqref{eq:coboundary-unconditional} to obtain
\begin{align}
 \|\Delta_{k-r}B_{k,L}\|_p
 \lesssim_q L^{-3/2-(b^2/2)(1/p-1/q)}.
 \label{eq:coboundary-active}
\end{align}
At positive lag $r$ only the scales $L\ge r$ can contribute.
Multiplication of \eqref{eq:coboundary-active} by $L^\eta$ and
summation over dyadic $L\ge r$ in \eqref{eq:construction} give
\begin{align}
 \theta_{r,p}
 \lesssim_q (1+r)^{\eta-3/2-(b^2/2)(1/p-1/q)} .
 \label{eq:coboundary-coefficient}
\end{align}
By \eqref{eq:budget}, choose $q>p$ so that
\[
 \ad+\eta-\tfrac32-\tfrac{b^2}{2}(1/p-1/q)<-1 .
\]
Summing \eqref{eq:coboundary-coefficient} with weight $r^\ad$ gives
$\Theta_{\ad,p}<\infty$. With $m$ in place of $p$ and $1/2$ in
place of $\ad$, the same argument applies because $\eta<b^2/(2m)$.
Thus $\Theta_{1/2,m}<\infty$.

By \eqref{eq:cov}, the covariances are now absolutely summable. Their sum is
$\lim_n s_n^2/n=1$ by \eqref{eq:coboundary-sum}.
Theorem~\ref{thm:nonuniform} applies at
moment order $m>\max\{3,p\}$. Since
$(1+|x|^m)^{-1}\lesssim(1+|x|^p)^{-1}$, it gives the claimed
polynomial bound with the prescribed $p$.

\smallskip
\noindent\textit{Convergence of the tail ratio.}
To prove \eqref{eq:coboundary-tail-ratio}, choose
$c^2/(2m)<\gamma<1/2$. Markov's inequality, the $L^m$ bound on $U_0$
and Mills' inequalities give
\begin{align*}
 \frac{\P(|U_n-U_0|>n^\gamma)}{1-\Phi(x_n)}
 \lesssim (1+x_n)n^{c^2/2-m\gamma}=o(1).
\end{align*}
From \eqref{eq:coboundary-sum}, for $0\le x\le x_n$,
\begin{align*}
 \P(S_n>v_nx)
 &\ge1-\Phi\big(v_nx/\sqrt n+n^{\gamma-1/2}\big)
       -\P(|U_n-U_0|>n^\gamma),\\
 \P(S_n>v_nx)
 &\le1-\Phi\big(v_nx/\sqrt n-n^{\gamma-1/2}\big)
       +\P(|U_n-U_0|>n^\gamma).
\end{align*}
For either choice of $v_n$, \eqref{eq:coboundary-sum} bounds
$|v_nx/\sqrt n-x|$ by $Cx_n/\sqrt n$. The logarithmic derivative
of $1-\Phi(t)$ has absolute value at most $C(1+\max(t,0))$.
Consequently
\begin{align*}
 \sup_{0\le x\le x_n}
 \bigg|\log\frac{1-\Phi\big(v_nx/\sqrt n\pm n^{\gamma-1/2}\big)}
                     {1-\Phi(x)}\bigg|
 \lesssim(1+x_n)\big(x_n/\sqrt n+n^{\gamma-1/2}\big)=o(1).
\end{align*}
Divide the two probability bounds by $1-\Phi(x)$ and use
$1-\Phi(x)\ge1-\Phi(x_n)$. This proves
\eqref{eq:coboundary-tail-ratio} along the full sequence.

\smallskip
\noindent\textit{Crossing the level.}
Take dyadic $n$ and $x_n-x_n^{-1}\le x\le x_n$. For either
normalization write $y=v_nx$ and $\nu=y/\sqrt n$.
By \eqref{eq:coboundary-sum}, $\nu=x+O(x_n/\sqrt n)$ throughout
this interval. Since $x_n^2/\sqrt n\to0$, $\phi(\nu)/\phi(x)\to1$
uniformly. The endpoint term $U_n$ is nonnegative, so
\[
 \{H_n>y+U_0\}\subseteq\{H_n+U_n-U_0>y\}=\{S_n>y\}.
\]
Condition on $U_0$, which is independent of $H_n$. Monotonicity of the
Gaussian density on $[0,\infty)$ gives
\begin{align}
 \P(H_n>y+U_0)
 &\ge1-\Phi(\nu)-n^{-1/2}\E U_0\,\phi(\nu)\nonumber\\
 &\ge1-\Phi(x)-C(1+x_n)n^{-1/2}\phi(x). \label{eq:baseline}
\end{align}
For the last inequality, $\phi(z)/\phi(x)\to1$ uniformly for $z$ between
$\nu$ and $x$. A second crossing can occur with $H_n\le y$. Put $d_n=n^\eta/2$ and let
\begin{align}
 E_n=\{y-d_n<H_n\le y,\ Z_{n,n}\ge t_n+1,\ U_0\le d_n\}.
 \label{eq:coboundary-crossing}
\end{align}
On $E_n$, the term with $L=n$ contributes $2d_n$ to $U_n$. Thus
$S_n\ge H_n+d_n>y$. Since $U_0\ge0$, the events $E_n$ and
$\{H_n>y+U_0\}$ are disjoint.

Conditional on $H_n=h$, $Z_{n,n}$ has mean $\rho_n h/\sqrt n$ and
variance $1-\rho_n^2$, where
$\rho_n=n^{-1/2}\sum_{r=0}^{n-1}a_{r,n}\to\rho>b/c$.
For $y-d_n<h\le y$ and $x_n-x_n^{-1}\le x\le x_n$,
\[
 \frac{h}{\sqrt n}=x+O\big((x_n+d_n)/\sqrt n\big)=x+o(1/x_n),\qquad
 \rho_n\frac{h}{\sqrt n}-t_n-1=(c\rho-b+o(1))\sqrt{\log n}.
\]
It follows uniformly that $q_n(h):=\P(Z_{n,n}\ge t_n+1\mid H_n=h)\to1$
and $\phi(h/\sqrt n)/\phi(x)\to1$. The pair $(H_n,Z_{n,n})$ uses only
innovations at times $1,\ldots,n$ and is independent of $U_0$. Therefore
\begin{align}
 \P(E_n)
 &=\P(U_0\le d_n)\int_{y-d_n}^y q_n(h)\,
            \frac{\phi(h/\sqrt n)}{\sqrt n}\,\dd h\nonumber\\
 &=(1+o(1))\,\frac{d_n}{\sqrt n}\phi(x)
   =\big(\tfrac12+o(1)\big)n^{\eta-1/2}\phi(x). \label{eq:coboundary-crossing-mass}
\end{align}
Add the probabilities of the two crossings. By \eqref{eq:baseline},
\[
 \P(S_n>y)-(1-\Phi(x))
 \ge \P(E_n)-C(1+x_n)n^{-1/2}\phi(x)
 \gtrsim n^{\eta-1/2}\phi(x),
\]
since $1+x_n=o(n^\eta)$. This proves \eqref{eq:excess}, and
$\phi(x)/(1-\Phi(x))\ge x$ for $x>0$ gives \eqref{eq:excess-relative}.
\end{proof}

Under the assumptions of Theorem~\ref{thm:nonuniform} with $p\ge3$,
\eqref{eq:relative-from-nonuniform} gives uniform convergence of the
tail ratio on $[0,\sqrt{\log n}]$. Indeed, $(1+x)e^{x^2/2}/(1+x^p)$ is
eventually increasing, and at $x=\sqrt{\log n}$ the right side of
\eqref{eq:relative-from-nonuniform} is $O((\log n)^{-(p-1)/2})$.

\smallskip
\noindent\textit{Comparison of the two weights.}
At $x_n=c\sqrt{\log n}$ the density is
$\phi(x_n)=(2\pi)^{-1/2}n^{-c^2/2}$. Compare the lower bound \eqref{eq:excess} with the two
absolute error bounds at this same point. By Mills' ratio,
$\phi(x_n)/(1-\Phi(x_n))\sim x_n$, so along dyadic $n$,
\begin{align}
 \frac{n^{\eta-1/2}\phi(x_n)}{n^{-1/2}(1+x_n^p)^{-1}}
 &\asymp n^{\eta-c^2/2}(\log n)^{p/2}\longrightarrow0,\nonumber\\
 \frac{n^{\eta-1/2}\phi(x_n)}{n^{-1/2}(1+x_n^3)(1-\Phi(x_n))}
 &\sim \frac{n^\eta}{c^2\log n}\longrightarrow\infty .
 \label{eq:weight-comparison}
\end{align}
The first line uses $\eta<c^2/2$ from \eqref{eq:budget}. The
polynomial bound holds for this process, as proved above by applying
Theorem~\ref{thm:nonuniform} at moment order $m$. More generally, under that theorem's assumptions with $p\ge3$,
multiplying the absolute error by any nonnegative weight bounded by
$C(1+|x|^p)$ gives a uniform $O(n^{-1/2})$ bound at $\ad=1/2$.

The second line of \eqref{eq:weight-comparison} rules out
\eqref{eq:cramer-tail-weight} even with $v_n=s_n$.
Since $\Theta_{\ad,p}$ is nondecreasing in $\ad$, a bound of this
form for the whole class on $0\le x\le c\sqrt{\log n}$ requires
\begin{align*}
 \ad\ge \tfrac12+c_p,\qquad c_p=\frac{c^2}{2p}.
\end{align*}
For fixed $c>0$ the necessary gap above $1/2$ thus satisfies
$c_p\asymp p^{-1}$. The construction leaves equality at
$1/2+c_p$ undecided. The same necessary condition holds if $1+x^3$ in
\eqref{eq:cramer-tail-weight} is replaced by any fixed polynomial positive
on the window, since at $x_n$ it grows at most as a power of $\log n$.
Since $\Theta_{1/2,m}<\infty$ with $m>3$,
Theorem~\ref{thm:uniform} gives the uniform
Kolmogorov bound for this process. For either choice of $v_n$, coupling $S_n$ to
$v_nH_n/\sqrt n$ gives the direct estimate
\begin{align*}
 \W_1(S_n,v_nZ)\le2\|U_0\|_1+|v_n-\sqrt n|\,\E|Z|\lesssim1 .
\end{align*}

\section{Verification of the model examples}\label{sec:proof-applications}

\subsection{The common dependence estimate}\label{sec:proof-examples-transfer}

Write $Y_j^{(0)}$ and $V_j^{(0)}$ for the quantities after replacing
$\varepsilon_0$. Taking $w=0$ in \eqref{eq:examples-functional} gives
$X_0\in L^p$. Since $(\eta+\kappa)/q\le1/p$, H\"older's inequality and
the sum norm on the product give, for $r\ge d$,
\begin{align}
 \theta_{r,p}
 &\le L\big\|\,\|V_r-V_r^{(0)}\|^\eta
             (1+\|V_r\|+\|V_r^{(0)}\|)^\kappa\big\|_p
 \lesssim \Big(\sum_{h=0}^{d-1}\|Y_{r-h}-Y_{r-h}^{(0)}\|_q\Big)^\eta .
 \label{eq:examples-transfer}
\end{align}
The remaining finitely many lags satisfy $\theta_{r,p}\le2\|X_0\|_p$.

Each coordinate in \eqref{eq:examples-transfer} can contribute. For
example, take independent Rademacher innovations $\varepsilon_k$, $Y_k=\varepsilon_{k-1}$
and $X_k=Y_{k-1}$. Replacing $\varepsilon_0$ changes $X_2$ with probability
$1/2$, although $Y_2$ depends only on $\varepsilon_1$.
If $\|Y_r-Y_r^{(0)}\|_q\lesssim(1+r)^{-\gamma}$, then
\[
 \Theta_{1/2,p}\lesssim 1+\sum_{r\ge d}\sqrt r\,(r-d+2)^{-\eta\gamma}
 <\infty\qquad(\eta\gamma>3/2).
\]
Geometric decay gives summability for every $\ad\ge0$.
For the linear process,
$\|Y_j-Y_j^{(0)}\|_q\le\|A_j\|_{\rm op}\|\varepsilon_0-\varepsilon'_0\|_q$
for $j\ge0$. Since $\eta\le1$, \eqref{eq:examples-transfer} gives
\[
 \sum_{r\ge d}\sqrt r\,\theta_{r,p}
 \lesssim \sum_{h=0}^{d-1}\sum_{r\ge d}\sqrt r\,\|A_{r-h}\|_{\rm op}^{\eta}
 \lesssim_d \sum_{j\ge1}\sqrt{1+j}\,\|A_j\|_{\rm op}^{\eta}.
\]
Together with the finitely many lags $r<d$, this proves the criterion
in \eqref{eq:examples-linear}.

\subsection{Verification for infinite-order GARCH models}\label{sec:proof-examples-infinite}

We use the replacement argument of
\cite[Section~3.5]{jirak:koestenberger:2024:arxiv} and keep the lag
explicit in the resulting recursion.

The finite-order construction passes to \eqref{eq:examples-augmented}
by truncating the two nonnegative sums and taking their monotone limit.
The contraction condition in \eqref{eq:examples-garch-moments} gives
the uniform bounds
\begin{align*}
 \|H_0\|_v\le\frac{\omega+\sum_j b_j}{1-\rho},\qquad
 \|Y_0\|_q=\|\varepsilon_0\|_q\,\|H_0\|_v^{1/(2\delta)}.
\end{align*}
These bounds justify the limit in $L^v$ for $H_k$ and in $L^q$ for $Y_k$.

Let $d_r=\|H_r-H_r^{(0)}\|_v$ for $r\ge1$. The replacement changes
the coefficient functions only at $j=r$. For $j<r$,
$c_j(\varepsilon_{r-j})$ is independent of both versions of $H_{r-j}$.
The triangle inequality now gives
\begin{align}
 d_r\le 2b_r+2\|H_0\|_v a_r+\sum_{j=1}^{r-1}a_jd_{r-j}.
 \label{eq:examples-garch-recursion}
\end{align}
To pass from $H_r$ to the return $Y_r$, write $\nu=1/(2\delta)$, so
$L_r=H_r^\nu$ and $v=q\nu$. Use the $\nu$-H\"older bound on the
power function for $\nu\le1$, and its derivative with H\"older's
inequality for $\nu>1$. Independence from $\varepsilon_r$ then gives
\begin{align}
 \|Y_r-Y_r^{(0)}\|_q
 =\|\varepsilon_0\|_q\,\|H_r^\nu-(H_r^{(0)})^\nu\|_q
 \lesssim d_r^{\,1\wedge\nu}.
 \label{eq:examples-garch-return}
\end{align}

For $z\ge1$ put $D_R(z)=\sum_{r=1}^R z^r d_r$. Summing
\eqref{eq:examples-garch-recursion} up to $R$ gives
\[
 D_R(z)\le 2\sum_{j\ge1}z^j(b_j+\|H_0\|_v a_j)
          +\Big(\sum_{j\ge1}z^j a_j\Big)D_R(z).
\]
If $\sum_j z^j a_j<1$ and $\sum_j z^j b_j<\infty$, let $R\to\infty$ to get
\begin{align}
 \sum_{r\ge1}z^r d_r
 \le\frac{2\sum_{j\ge1}z^j(b_j+\|H_0\|_v a_j)}
           {1-\sum_{j\ge1}z^j a_j}. \label{eq:examples-garch-geometric}
\end{align}
Taking $z>1$ proves geometric decay. Taking $z=1$ gives $\sum_r d_r<\infty$.

For polynomial decay, suppose $a_j+b_j\lesssim(1+j)^{-\gamma}$ with
$\gamma>1$. Choose $0<\lambda<1$ so that $\rho(1-\lambda)^{-\gamma}<1$,
and put $M_R=\max_{1\le r\le R}(1+r)^\gamma d_r$.
For $r\le R$, split the convolution in \eqref{eq:examples-garch-recursion}
at $j=\lambda r$. The two parts satisfy
\[
 \begin{aligned}
 (1+r)^\gamma\sum_{1\le j\le\lambda r}a_jd_{r-j}
   &\le (1-\lambda)^{-\gamma}\rho M_R,\\
 (1+r)^\gamma\sum_{\lambda r<j<r}a_jd_{r-j}
   &\lesssim_\lambda \sum_{k\ge1} d_k .
 \end{aligned}
\]
Hence $M_R\le C_\lambda+\rho(1-\lambda)^{-\gamma}M_R$, uniformly in $R$.
This proves $d_r\lesssim(1+r)^{-\gamma}$. Now \eqref{eq:examples-garch-return}
and \eqref{eq:examples-transfer} give \eqref{eq:examples-garch-rate}.
For related resolvent estimates for $\mathrm{ARCH}(\infty)$, see
Appleby and Daniels~\cite{appleby_daniels_2012}.

For squared returns the decay condition can be read directly from the
variance recursion. Take $q=2p$ and assume \eqref{eq:examples-garch-moments}
and \eqref{eq:examples-garch-polynomial} with $v=p$. For
$X_k=Y_k^2-\E Y_0^2$, independence of $\varepsilon_r$ from both versions
of $H_r=L_r^2$ gives, for $r\ge1$,
\begin{align*}
 \theta_{r,p}
 =\|\varepsilon_r^2(H_r-H_r^{(0)})\|_p
 =\|\varepsilon_0\|_{2p}^2\,d_r
 \lesssim (1+r)^{-\gamma}.
\end{align*}
Under these same moment conditions one can also keep the exponent
$\gamma$ for the returns themselves. Since $H_r,H_r^{(0)}\ge\omega$,
the identity $|\sqrt s-\sqrt t|=|s-t|/(\sqrt s+\sqrt t)$ gives
\begin{align*}
 \|Y_r-Y_r^{(0)}\|_p
 \le \frac{\|\varepsilon_0\|_p}{2\sqrt\omega}
      \|H_r-H_r^{(0)}\|_p
 \lesssim (1+r)^{-\gamma}.
\end{align*}
Thus $\gamma>3/2$ suffices for either observable when the contraction
in \eqref{eq:examples-garch-moments} holds in $L^p$ and $\varepsilon_0\in L^{2p}$.
For the logarithmic model, iteration of the recursion gives
$\|H_0\|_\infty\le(\omega+\sum_j b_j)/(1-\rho)=:M$.
On $[-M,M]$ the map $u\mapsto e^{u/2}$ has derivative at most $e^{M/2}/2$.
Thus for $r\ge1$,
\[
 \|Y_r-Y_r^{(0)}\|_q
 \le \tfrac12\|\varepsilon_0\|_q e^{M/2}\,
        \|H_r-H_r^{(0)}\|_\infty.
\]
The right side decays geometrically for finite orders and is
$O(r^{-\gamma})$ under \eqref{eq:examples-garch-polynomial}. In the
latter case \eqref{eq:examples-transfer} applies if $\eta\gamma>3/2$.

\subsection{Volterra processes}\label{sec:proof-examples-volterra}

For the replacement calculation see Wu~\cite[Example~3, (14)]{wu_2011_asymptotic_theory}
and Berkes, Liu and Wu~\cite[Example~2.3, (2.16)--(2.18)]{berkes2014}.
For an infinite Volterra series, the constant in their estimate (2.18)
must depend on the order $s$ as well as on the moment index.

To see this, take Rademacher innovations and, for an integer $s\ge2$,
the finite Volterra process
\begin{align*}
 Y_k=\varepsilon_{k-1}\prod_{j=1}^{s-1}
       \frac{\varepsilon_{k-2j}+\varepsilon_{k-(2j+1)}}{\sqrt2}.
\end{align*}
There are $2^{s-1}$ monomials, each of degree $s$, with coefficient
$2^{-(s-1)/2}$, and every lag set contains $1$. Hence
\begin{align*}
 \sum_{\substack{|J|=s\\1\in J}}a_J^2=1,\qquad
 \|\varepsilon_0\|_4=1,\\
 \|Y_1-Y_1^{(0)}\|_4^4
 =\E|\varepsilon_0-\varepsilon'_0|^4
   \prod_{j=1}^{s-1}\E\Big|
       \frac{\varepsilon_{1-2j}+\varepsilon_{-2j}}{\sqrt2}\Big|^4
 =8\cdot2^{s-1}.
\end{align*}
Thus the right side of (2.18) in \cite{berkes2014} is constant in $s$,
whereas its left side diverges. We retain the order in the moment
bound below; the resulting estimate applies to every real $q\ge2$.

Take finitely many coefficients of order $s$ and group the terms
by their largest lag $j$. As we reveal $\varepsilon_k,\varepsilon_{k-1},\ldots$,
each group is a martingale difference. Indeed, all remaining factors
are already known when the centered innovation $\varepsilon_{k-j}$ is
revealed. Applying \eqref{eq:mart} from the proof of Lemma~\ref{lem:window}
and using independence of this last factor gives
\begin{align}
 \Big\|\sum_{|J|=s}a_J\prod_{i\in J}\varepsilon_{k-i}\Big\|_q^2
 &\le M_q^2\sum_{j\ge0}
 \Big\|\sum_{\substack{|J|=s\\\max J=j}}a_J
           \prod_{i\in J\setminus\{j\}}\varepsilon_{k-i}\Big\|_q^2
 \notag\\
 &\le M_q^{2s}\sum_{|J|=s}a_J^2 .
 \label{eq:examples-volterra-moment}
\end{align}
For the second inequality repeat the first one on the remaining
$s-1$ factors, with the empty product equal to one. Applying
\eqref{eq:examples-volterra-moment} to tails of each order and then
summing over $s$ by \eqref{eq:examples-volterra-sum} gives convergence
of \eqref{eq:examples-volterra} in $L^q$.

Replacing $\varepsilon_0$ in $Y_r$ changes precisely the terms whose
lag set contains $r$. In each of these terms the changed factor occurs
only once, so
\begin{align*}
 Y_r-Y_r^{(0)}
 =(\varepsilon_0-\varepsilon'_0)
   \sum_{s\ge1}\sum_{\substack{|J|=s\\r\in J}}a_J
                   \prod_{j\in J\setminus\{r\}}\varepsilon_{r-j}.
\end{align*}
The $L^2$ calculation appears in Wu~\cite[Example~3, following (14)]{wu_2011_asymptotic_theory}.
For $q\ge2$, independence of the two factors and
\eqref{eq:examples-volterra-moment} at order $s-1$ give
\begin{align}
 \|Y_r-Y_r^{(0)}\|_q
 \le \|\varepsilon_0-\varepsilon'_0\|_q
     \sum_{s\ge1}M_q^{s-1}
        \Big(\sum_{\substack{|J|=s\\r\in J}}a_J^2\Big)^{1/2}.
 \label{eq:examples-volterra-change}
\end{align}
If the sum in \eqref{eq:examples-volterra-change} is
$O((1+r)^{-\gamma})$ with $\eta\gamma>3/2$, then
\eqref{eq:examples-transfer} gives $\Theta_{1/2,p}<\infty$.

For the quadratic example, the only nonzero coefficients are
$a_{\{0,j\}}=b_j$. Thus \eqref{eq:examples-volterra-change} gives the
stated decay condition.

\appendix
\section{The Fuk--Nagaev and convolution inequalities}\label{app:inequalities}

\begin{lem}[A two-sided Fuk--Nagaev inequality]\label{lem:fn}
Let $(X_k)_{k\in\Z}$ be centered and stationary with representation
\eqref{eq_structure_condition}. Suppose $p>2$, $\ad\ge1/2$ and $\Theta_{\ad,p}<\infty$. For every nonempty finite
consecutive interval $I$ of length $N$, every integer $m\ge1$ and every
$u>0$,
\begin{align}
 \P\big(|S_I|\ge\sqrt N\,u\big)
 &\lesssim N^{1-p/2}u^{-p}+\exp(-c u^2), \label{eq:fn}\\
 \P\big(|S_{I,m}-S_I|\ge\sqrt N\,u\big)
 &\lesssim \frac{N^{1-p/2}}{m^{1+p(\ad-1/2)}u^p}
             +\exp(-c m^{2\ad}u^2).
 \label{eq:fn-remainder}
\end{align}
The constants depend only on $p$ and $\Theta_{\ad,p}$.
\end{lem}

\begin{proof}
For the remainder in \eqref{eq:fn-remainder}, group the omitted lags
into $[j,2j)$ with $j=m,2m,4m,\ldots$. By \eqref{eq:one-shell-sum}
and \eqref{eq:envelope}, every consecutive block $B$ satisfies
\begin{align}
 \|S_{B,2j}-S_{B,j}\|_p
 \lesssim \sqrt{|B|}\sum_{r=j}^{2j-1}\theta_{r,p}
 \le \sqrt{|B|}\,j^{-\ad}\Theta_{\ad,p}. \label{eq:fn-scale-moment}
\end{align}
For $B=I$, \eqref{eq:fn-scale-moment} gives
\[
 \sum_{\nu\ge0}\|S_{I,2^{\nu+1}m}-S_{I,2^\nu m}\|_p
 \lesssim \sqrt N\,m^{-\ad}\sum_{\nu\ge0}2^{-\nu\ad}<\infty .
\]
The series converges absolutely almost surely. Its partial sums
telescope, and \eqref{eq:interval} identifies the limit. Thus
\begin{align}
 S_I-S_{I,m}=\sum_{\nu=0}^\infty
       \big(S_{I,2^{\nu+1}m}-S_{I,2^\nu m}\big).
 \label{eq:fn-telescoping}
\end{align}

At a fixed $j$ we use the blocking argument of Liu, Xiao and
Wu~\cite[proof of Theorem~2, (3.7)--(3.10)]{Wu_fuk_nagaev}. Partition $I$ into consecutive
blocks of length $4j$, shortening the last as needed. For a block
$B=[a,b]\cap\Z$, the difference $S_{B,2j}-S_{B,j}$ uses only
innovations in $[a-2j+1,b+2j-1]$. A full block of length $4j$
separates successive blocks of the same parity, so their innovation
intervals are disjoint. Thus the odd block sums are independent, as
are the even block sums.
Since $|B|\le4j$ and $\sum_B|B|=N$, \eqref{eq:fn-scale-moment} gives
\begin{align}
 \sum_B\E|S_{B,2j}-S_{B,j}|^2
 &\lesssim j^{-2\ad}\sum_B |B|=N j^{-2\ad},\nonumber\\
 \sum_B\E|S_{B,2j}-S_{B,j}|^p
 &\lesssim j^{-\ad p}\sum_B |B|^{p/2}
 \le j^{-\ad p}(4j)^{p/2-1}N
 \lesssim \frac{N}{j^{1+p(\ad-1/2)}} .
 \label{eq:fn-block-moments}
\end{align}
For independent centered summands $V_i$, the Fuk--Nagaev
inequality~\cite{fuk1971probability}, in the form \cite[(1.2)]{Wu_fuk_nagaev}, gives
\begin{align}
 \P\Big(\Big|\sum_i V_i\Big|\ge z\Big)
 \le C_p z^{-p}\sum_i\E|V_i|^p
  +2\exp\bigg(-\frac{c_p z^2}{\sum_i\E V_i^2}\bigg).
 \label{eq:fn-independent}
\end{align}
Apply \eqref{eq:fn-independent} at $z/2$ to the odd and even block
sums separately. Adding the two probabilities and using
\eqref{eq:fn-block-moments} yields, for $z>0$,
\begin{align}
 \P\big(|S_{I,2j}-S_{I,j}|\ge z\big)
 \lesssim \frac{N}{j^{1+p(\ad-1/2)}z^p}
                +\exp(-c z^2j^{2\ad}/N).
 \label{eq:fn-scale}
\end{align}

Put $y=\sqrt N\,u$ and choose thresholds
\[
 z_\nu=(1-2^{-1/(2p)})\,2^{-\nu/(2p)}y,\qquad \sum_{\nu\ge0} z_\nu=y .
\]
The union bound in \eqref{eq:fn-telescoping} and the one-scale estimate
\eqref{eq:fn-scale} give
\begin{align*}
 \P\big(|S_{I,m}-S_I|\ge y\big)
 &\le \sum_{\nu\ge0}
     \P\big(|S_{I,2^{\nu+1}m}-S_{I,2^\nu m}|\ge z_\nu\big)\\
 &\lesssim \frac{N}{m^{1+p(\ad-1/2)}y^p}
       \sum_{\nu\ge0}2^{-\nu(1/2+p(\ad-1/2))}
       +\sum_{\nu\ge0}\exp\big(-c m^{2\ad}u^2\,2^{\nu(2\ad-1/p)}\big).
\end{align*}
The first series is bounded by $\sum_{\nu\ge0}2^{-\nu/2}$.
For the second put $w=m^{2\ad}u^2$ and $a=2\ad-1/p\ge1-1/p>0$.
When $w\ge1$, $2w\,2^{a\nu}\ge w+2^{a\nu}$, so
\[
 \sum_{\nu\ge0}e^{-cw2^{a\nu}}
 \le e^{-cw/2}\sum_{\nu\ge0}e^{-c2^{(1-1/p)\nu}/2}
 \lesssim e^{-cw/2}.
\]
For $w<1$ use the trivial probability bound $1\le e^{c/2}e^{-cw/2}$.
This proves \eqref{eq:fn-remainder}.

Finally, $S_{I,1}=\sum_{k\in I}\E[X_k\mid\varepsilon_k]$ is a sum of
independent centered variables with $L^p$ norms at most $\|X_0\|_p$.
Apply \eqref{eq:fn-independent} to $S_{I,1}$ and
\eqref{eq:fn-remainder} at $m=1$ to the difference. This gives
\begin{align*}
 \P(|S_I|\ge y)
 &\le \P(|S_{I,1}|\ge y/2)+\P(|S_I-S_{I,1}|\ge y/2)\\
 &\lesssim N y^{-p}+\exp(-c y^2/N),
\end{align*}
which is \eqref{eq:fn}.
\end{proof}

The comparison \eqref{eq:uniform-gaussian-blocks} in the proof of
Theorem~\ref{thm:uniform} uses the following inequality of
Mattner~\cite[Theorem~3.2]{mattner:2024:convolution}.
Write $F_1*F_2$ for the distribution function of the sum of two
independent variables with distribution functions $F_1,F_2$.

\begin{lem}[Mattner's convolution inequality]\label{lem:mattner}
Let $F_1,F_2,H_1,H_2$ be distribution functions on $\R$, with
$L_i=\Lip(H_i)<\infty$ for $i=1,2$. With $u_+=\max(u,0)$, put
\begin{align*}
 D_i=\max\Big\{\int_\R\big(F_i(x)-H_i(x)\big)_+\,\dd x,\,
                \int_\R\big(H_i(x)-F_i(x)\big)_+\,\dd x\Big\}.
\end{align*}
Then
\begin{align}
 \|F_1*F_2-H_1*H_2\|_\infty
 \le \Big(\sqrt{L_2 D_1}+\sqrt{L_1 D_2}\Big)^2 .
 \label{eq:mattner-convolution}
\end{align}
\end{lem}

If $V_i$ and $G_i$ have distribution functions $F_i$ and $H_i$ and
the same finite mean, then $\int_\R(F_i-H_i)\,\dd x=\E G_i-\E V_i=0$.
The two integrals defining $D_i$ are therefore equal, and
\eqref{eq:wasserstein-duality} gives
\begin{align}
 D_i=\frac12\int_\R|F_i(x)-H_i(x)|\,\dd x=\frac12\W_1(V_i,G_i).
 \label{eq:mattner-equal-mean}
\end{align}

\section*{Statement on the use of AI}

The author developed all concepts and ideas for the upper bounds, with AI assistance for the computations. The lower bounds were largely derived by AI with input from the author.
AI was also used to check spelling, assist with writing, and assess the correctness of the proofs.

\end{document}